\documentclass[12pt, a4paper]{article}

\pdfoutput=1
\usepackage{graphicx}
\graphicspath{{./Figures/}}
\usepackage{subfigure}

\usepackage{amssymb,latexsym}

\usepackage[nocompress]{cite}

\usepackage{setspace}

\usepackage{amsmath}

\usepackage{mathrsfs,amsfonts}

\usepackage{amsthm,amsxtra}

\usepackage[final]{showkeys}

\usepackage{stmaryrd}

\usepackage{algorithm}
\usepackage{algorithmicx}
\usepackage{algpseudocode}
\usepackage{mathtools}

\usepackage{yhmath}

\usepackage[debug,pdftex,colorlinks=true, 
linkcolor=blue, bookmarksopen=false,
plainpages=false,pdfpagelabels]{hyperref}

\usepackage[openbib]{currvita}

\usepackage{fancyhdr}

\newtheorem{theorem}{Theorem}[section]
\newtheorem{lemma}[theorem]{Lemma}

\newcommand{\supp}{\operatorname{supp}}

\newcommand{\eps}{\varepsilon}

 \newcommand{\bbE}{\mathbb E}
 \newcommand{\bbN}{\mathbb N}
 
\newcommand{\bbR}{\mathbb R} \newcommand{\bbS}{\mathbb S}
\newcommand{\bbZ}{\mathbb Z} 

 \newcommand{\cJ}{\mathcal J}
 \newcommand{\cL}{\mathcal L}
 
\newcommand{\cO}{\mathcal O} \newcommand{\cP}{\mathcal P} 
 \newcommand{\cR}{\mathcal R}
\newcommand{\cS}{\mathcal S} \newcommand{\cT}{\mathcal T}

\newcommand{\aver}[1]{\langle {#1} \rangle}

\newenvironment{keywords}
{\noindent{\bf Key words.}\small}{\par\vspace{1ex}}

\makeatletter
\newcommand{\chapterauthor}[1]{%
	{\parindent0pt\vspace*{-25pt}%
		\linespread{1.1}\large\scshape#1%
		\par\nobreak\vspace*{35pt}}
	\@afterheading%
}
\makeatother

\usepackage{xcolor}
\newcommand{\R}{\mathbb R}

\newcommand{\T}{\mathbb T}

\newcommand{\vect}[1]{\boldsymbol{#1}}
\newcommand{\relu}{\mathrm{ReLU}}
\DeclareMathOperator{\dist}{dist}

\title{Sharp \texorpdfstring{$L^2$}{L2} approximation
by shallow \texorpdfstring{$\relu^k$}{ReLU-power} networks in isotropic Sobolev spaces}
\author{Yimin Zhong~\thanks{Department of Mathematics and Statistics, Auburn University, Auburn, AL 36830;
yzz0225@auburn.edu}\and Jiaxin Zhou~\thanks{Department of Mathematics and Statistics, Auburn University, Auburn, AL 36830;
jiz0004@auburn.edu}}

\date{}

\begin{document}
\maketitle

\begin{abstract}
In this work, we determine the worst-case $L^2$ error of shallow $\relu^k$ networks on the unit ball of $H^s(\mathbb B_1^d)$ for $d\ge 2$. The error is at order of $n^{-s/d}$ for $s<d(k+1)$,
$n^{-(k+1)}$ for $s>d(k+1)$, and $(\log(2+n)/n)^{k+1}$ at $s=d(k+1)$. 
\end{abstract}

\section{Introduction}
Let $\Omega=\mathbb B_1^d$ be the unit ball in $\bbR^d$, $d\ge 2$. For an integer $k\ge 1$, let $\sigma_k(t) = (\max \{0, t\})^k$ be the $\relu^k$ activation function. Following the notation in~\cite{mao2026approximation}, the shallow $\relu^k$ neural networks of width at most $n$ belong to the class
\begin{equation*}
     \Sigma_n^k(\bbR^d)=\left\{\sum_{i=1}^n a_i\sigma_k(\vect{w}_i\cdot\vect{x}+b_i)
       \ \middle|\ a_i,b_i\in\bbR,\ \vect{w}_i\in\bbR^d\right\}.
\end{equation*}
For $s > 0$, the restriction norm on $H^s(\Omega) = W^s(L_2(\Omega))$ is standard
\begin{equation*}
    \|f\|_{H^s(\Omega)} = \inf_{F|_{\Omega} = f} \|F\|_{H^s(\bbR^d)},\qquad \|F\|_{H^s(\bbR^d)}^2 = \int_{\bbR^d} (1 + |\vect{\xi}|^2)^s |\widehat{F}(\vect{\xi})|^2 \, d\vect{\xi},
\end{equation*}
where $\widehat{F}$ is the unitary Fourier transform of $F$. Let $f\in H^s(\Omega)$ be a real-valued function. The worst-case $L^2$ error is 
\begin{equation*}
    E_n(s) = \sup_{\|f\|_{H^s(\Omega)}\le 1} \inf_{g\in \Sigma_n^k(\bbR^d)} \|f - g\|_{L^2(\Omega)}.
\end{equation*}
In this work, we aim to determine a sharp estimate for $E_n(s)$ for all $s > 0$.
\subsection{Motivation}
In~\cite{mao2026approximation}, Mao, Siegel and Xu proved the upper bound $E_n(s)\lesssim n^{-s/d}$ for $0 < s \le s_{\ast} = k + (d+1)/2$ and the lower bound $E_n(s) \gtrsim (n \log (2 + n))^{-s/d}$ for every $s > 0$. The remaining logarithmic gap and the approximate rates above $s_{\ast}$ remained open in their work. Recently, Li and Zhang~\cite{li2026shallow} gave an upper bound on the mixed Sobolev spaces. Since $\prod_{i}(1 + |\xi_i|^2)^{s/d} \le (1 + |\vect{\xi}|^2)^s$, their result can be applied to an extension on a cube containing $\Omega$, which gives the upper bound of $n^{-\min\{s/d, k+1\}}$ up to logarithmic factors. In this work, we go one step further to determine sharply when the logarithmic factor is necessary.

\subsection{Main result}
Our main result is the following sharp estimate of $E_n(s)$. 
\begin{theorem}
    Let $d\ge 2$ and $k\ge 1$ be integers. Take $s_{\rm c} = d(k+1)$. For every $s > 0$ and width $n\ge 1$, 
    \begin{equation}\label{eq: main}
        E_n(s) \asymp_{d, k, s} \begin{cases}
            n^{-s/d}, & 0<s<s_{\rm c},\\
            n^{-(k+1)} (\log(2+n))^{k+1}, & s=s_{\rm c},\\
            n^{-(k+1)}, & s>s_{\rm c}.
        \end{cases}
    \end{equation}
\end{theorem}
This theorem shows that the logarithmic factor is necessary only at the critical index $s_{\rm c}$ for $d\ge 2$. In particular, for $d=1$, ~\cite[Corollary 1.5]{li2026shallow} has established the sharp estimate $E_n(s)\asymp n^{-\min(s, k+1)}$ without the logarithmic factor. Thus, the critical index $s_{\rm c}$ is only special in higher dimensions.

The rest of the work is organized as follows. We first prove the upper bound in Section~\ref{sec: up} and then the lower bound in Section~\ref{sec: lo}. We present the conclusion in Section~\ref{sec: con}.

\subsection{AI disclosure}
We initiated this work when preparing for a graduate course on deep learning, and we did not use AI tools for the upper bounds (originally as homework) and the simple cases of lower bounds. However, the authors could not fully close the gap in the power of the logarithmic factor for the critical case $s=s_{\rm c}$. Thus, we gave our proof to GPT-6 Astra, and it returned a recent preprint~\cite{li2026shallow} on a similar idea for the upper bounds and an interesting approach for constructing a radial target for the critical case. The authors integrated its construction in Section~\ref{sec: lo}, and we are responsible for all work presented. We formalized the main result in Lean 4 using GPT-6 Astra at~\href{https://github.com/lowrank/shallow-sobolev-lean}{https://github.com/lowrank/shallow-sobolev-lean}.

\section{Upper bound}\label{sec: up}
In this section, we prove the upper bound. We approximate the group of Fourier modes with $\relu^k$ networks in a dyadic band decomposition, and then sum over the bands. This method follows a similar idea in~\cite{li2026shallow}. 

\subsection{Approximation on dyadic Fourier bands}
Let $Q = (-\pi, \pi)^d$ and $\mathbb T = \bbR/(2\pi \bbZ)$. We assign normalized measures on $Q$ and the torus $\mathbb T$, and write $\vect{x}=(x_1,\vect{x}')$, $x_1\in\bbR$, $\vect{x}'\in\bbR^{d-1}$. 
\begin{lemma}\label{lem: band}
    Let $R \ge 1$ be an integer, and let
    \begin{equation}\label{eq: P sum}
        P(\vect{x}) = \sum_{m, \vect{\nu}} c_{m,\vect{\nu}} e^{{\rm i}(m x_1 + \vect{\nu}\cdot \vect{x}')}, \qquad R\le |m| < 2R,\qquad |\vect{\nu}|_{\infty} \le 2R. 
    \end{equation}
    For each $\Lambda \ge 1$, there is a family of $\relu^k$ networks $G_{\tau}$, indexed by a shift variable $\tau\in[0, 2\pi]$, of width at most $C_{d, k} R^d \Lambda$, and 
    \begin{equation}~\label{eq: err}
        \|P - G_{\tau}\|_{L^2(Q)} \lesssim_{d,k}  \Lambda^{-(k+1)} \|P\|_{L^2(Q)}.
    \end{equation}
    Moreover, let $\tau\in [0, 2\pi]$ be uniformly sampled, then $\bbE_{\tau}[P - G_{\tau}]$ in $x_1$ variable has Fourier support in $R \le |m| < 2R$. 
\end{lemma}
\begin{proof}
    Let the cutoff function $\chi\in C_c^{\infty}((-\pi, \pi)^{d-1})$ and equal to one on $[-\pi/2, \pi/2]^{d-1}$. Denote 
    \begin{equation*}
        \phi(\vect{p}) = (2\pi)^{1-d} \int_{\bbR^{d-1}} \chi(\vect{y}) e^{-{\rm i} \vect{p}\cdot \vect{y}} d\vect{y}. 
    \end{equation*}
    Then the Fourier coefficient of $\chi(\vect{y}) e^{{\rm i} \vect{p}\cdot \vect{y}}$ at $\vect{\ell}$ is $\phi(\vect{\ell} - \vect{p})$. For each $(m, \vect{\nu})$, we take $\vect{p}_{m, \vect{\nu}} = 4R \vect{\nu}/m$ and $\vect{y}_m = m \vect{x}'/(4R)$, then $\vect{\nu}\cdot \vect{x}' = \vect{p}_{m, \vect{\nu}} \cdot \vect{y}_m$ and 
    \begin{equation*}
        |\vect{y}_m|_{\infty} < 2R (\pi) / (4R) = \frac{\pi}{2}.
    \end{equation*}
    Set $\varphi_{\vect{\ell}}(\vect{x}) = x_1 + \vect{\ell}\cdot \vect{x}'/(4R)$. Then~\eqref{eq: P sum} can be rewritten as 
    \begin{equation*}
        P(\vect{x}) = \sum_{\vect{\ell}} K_{\vect{\ell}} \left( \varphi_{\vect{\ell}}(\vect{x}) \right),\qquad K_{\vect{\ell}}(t) = \sum_{R\le |m|<2R} b_{m, \vect{\ell}} e^{{\rm i }m t},\qquad b_{m,\vect{\ell}} = \sum_{\vect{\nu}} c_{m,\vect{\nu}} \phi(\vect{\ell} - \vect{p}_{m,\vect{\nu}}).
    \end{equation*}
    Let $w_{\vect{\ell}}=1+|\vect{\ell}|_\infty/R$, we claim that
    \begin{equation}\label{eq: K P}
        \sum_{\vect{\ell}}w_{\vect{\ell}}^{2r}\|K_{\vect{\ell}}\|_{L_2(\T)}^2\lesssim_{d, r} \|P\|_{L_2(Q)}^2.
    \end{equation}
    for any fixed $r\in \bbN$. Denote the bi-infinite matrix $\mathsf{A} = (\mathsf{A}_{\vect{\ell}, \vect{\nu}})$ as
    \begin{equation*}
        \mathsf{A}_{\vect{\ell}, \vect{\nu}} = w_{\vect{\ell}}^r \phi(\vect{\ell} - \vect{p}_{m,\vect{\nu}}).
    \end{equation*}
    By Cauchy-Schwartz, 
    \begin{equation*}
        \sum_{\vect{\ell}} \left| \sum_{\vect{\nu}} \mathsf{A}_{\vect{\ell}, \vect{\nu}} c_{m, \vect{\nu}} \right|^2 \le \left( \sup_{\vect{\ell}} \sum_{\vect{\nu}} |\mathsf{A}_{\vect{\ell}, \vect{\nu}}| \right) \sum_{\vect{\nu}} |c_{m,\vect{\nu}}|^2 \sum_{\vect{\ell}} |\mathsf{A}_{\vect{\ell}, \vect{\nu}}|.
    \end{equation*}
    Since $\phi$ decays faster than any polynomial rate, the sums over $\mathsf{A}_{\vect{\ell}, \vect{\nu}}$ are uniformly bounded by a constant that only depends on $d$ and $r$. Thus, summing in $m$ gives~\eqref{eq: K P}. 

    Next, we construct a spline approximation to $e^{{\rm i} m t}$. Choose an integer $M\ge 4R$ and lattice knots $\tau + \frac{2\pi \bbZ}{M}$ for the spline. Define
    \begin{equation*}
        S_{m, M}(t; \tau) = \sum_{q\in\bbZ} \left( \frac{m}{m + qM}\right)^{k+1} e^{{\rm i} (m+ qM) t - {\rm i} q M \tau}.
    \end{equation*}
   Because $k+1 \ge 2$, the summation converges absolutely for each $\tau$, and averaging in $\tau$ gives 
    \begin{equation}\label{eq: aver}
        \frac{1}{2\pi }\int_{0}^{2 \pi} S_{m, M}(t; \tau) d\tau = e^{{\rm i} m t}. 
    \end{equation}
    We claim $S_{m, M}(t;\tau)$ is a spline approximation to $e^{{\rm i} m t}$ for each $\tau$. To see this, we differentiate $S_{m, M}(t;\tau)$ in $t$ for $(k+1)$ times in the sense of distribution,
    \begin{equation*}
        \partial_t^{k+1}  S_{m, M}(t;\tau) = ({\rm i} m)^{k+1} e^{{\rm i} m t} \frac{2\pi}{M} \sum_{j\in \bbZ} \delta_{\tau + 2\pi j / M}.  
    \end{equation*}
    Thus, $S_{m, M}(t;\tau)$ is a polynomial of degree at most $k$ between the knots. Moreover, we find the frequencies in $S$ satisfy
    \begin{equation*}
        |m + q M| \ge |q| \frac{M}{2} \ge R,\qquad q\neq 0.
    \end{equation*}
    Therefore, 
    $ \sum_{m} b_{m,\vect{\ell}} S_{m, M}(t; \tau) $ is a spline approximation to $K_{\vect{\ell}}(t)$, both are with Fourier support in $\{|q|\ge R\}$.
    
    Let $I\subset \bbZ^{d-1}$ be any index set. Suppose for each $\vect{\ell}\in I$, $h_{\vect{\ell}}\in L^2(\mathbb T)$ has Fourier support in $\{|q|\ge R \}$. Then,
    \begin{equation*}
       \sum_{\vect{\ell}} h_{\vect{\ell}}(  \varphi_{\vect{\ell}}(\vect{x})  ) = \sum_{|q|\ge R} \sum_{\vect{\ell}} \widehat{h}_{\vect{\ell}}(q) e^{{\rm i} q x_1 + {\rm i} q \vect{\ell}\cdot \vect{x}'/(4R)} .
    \end{equation*}
    Using Parseval's identity on $x_1$, and let $Q' = (-\pi, \pi)^{d-1}$, $\gamma_q = \frac{q}{4R}$, then for any multi-index set $\mathcal{L}$,  
    \begin{equation*}
    \begin{aligned}
        \left\| \sum_{\vect{\ell}\in \cL} h_{\vect{\ell}}(  \varphi_{\vect{\ell}}(\vect{x})  )  \right\|_{L^2(Q)}^2 &= \sum_{|q|\ge R} \frac{1}{|Q'|} \int_{Q'} \left| \sum_{\vect{\ell}\in\cL} \widehat{h}_{\vect{\ell}}(q) e^{ {\rm i} q \vect{\ell}\cdot \vect{x}'/(4R)}  \right|^2  d\vect{x}' \\
        &= \sum_{|q|\ge R} \frac{1}{|\gamma_q Q'|} \int_{|\gamma_q| Q'} \left| \sum_{\vect{\ell}\in\cL} \widehat{h}_{\vect{\ell}}(q) e^{ {\rm i}  \vect{\ell}\cdot \vect{z}_q}  \right|^2  d\vect{z}_q,\qquad \vect{z}_q:= \gamma_q \vect{x}' \\
        &\le \sum_{|q|\ge R} \frac{1}{|\gamma_q Q'|} \int_{\lceil |\gamma_q| \rceil Q'} \left| \sum_{\vect{\ell}\in\cL} \widehat{h}_{\vect{\ell}}(q) e^{ {\rm i}  \vect{\ell}\cdot \vect{z}_q}  \right|^2  d\vect{z}_q\\
        &= \sum_{|q|\ge R}\left( \frac{ \lceil |\gamma_q| \rceil  }{|\gamma_q|} \right)^{d-1} \sum_{\vect{\ell}\in\cL} |\widehat{h}_{\ell}(q)|^2 
    \end{aligned}
    \end{equation*}
    where $\lceil |\gamma_q| \rceil Q'$ enlarges the domain into more periods. Since $|\gamma_q|\ge \frac{R}{4R} = \frac{1}{4}$, the prefactor $\left( \frac{ \lceil |\gamma_q| \rceil  }{|\gamma_q|} \right)^{d-1}$ is at most $5^{d-1}$. Using the explicit construction of $S_{m, M}$, we also have 
    \begin{equation}\label{eq: hl}
    \begin{aligned}
        \|K_{\vect{\ell}} - \sum_{m} b_{m,\vect{\ell}} S_{m, M}(t; \tau)\|_{L^2(\mathbb T)}^2 &= \sum_{m} |b_{m, \vect{\ell}}|^2 \sum_{q\neq 0} \left|\frac{m}{m+  qM}\right|^{2(k+1)} \\& \lesssim_k \left(\frac{R}{M}\right)^{2(k+1)} \|K_{\vect{\ell}}\|_{L^2(\mathbb T)}^2.
    \end{aligned}  
    \end{equation}
    Select $M_{\vect{\ell}} = \lfloor R \Lambda w_{\vect{\ell}}^{-(d+1)}\rfloor$. We construct the approximation $G_{\tau}$ as follows. Let $I = \{\vect{\ell}: M_{\vect{\ell}} \ge 4R \} $, if $\vect{\ell}\in I$, we keep the spline approximation to $K_{\vect{\ell}}$ otherwise we skip. Using~\eqref{eq: aver}, if $\vect{\ell}\in I$, the mean error in $\tau$ vanishes. If $\vect{\ell}\notin I$,  the mean error is $K_{\vect{\ell}}$, which only consists of frequencies $R\le |m| < 2R$ in $x_1$. By setting $r=(d+1)(k+1)$ in~\eqref{eq: K P}, the skipped part satisfies $\Lambda w_{\vect{\ell}}^{-(d+1)} < 4$ and has approximation error 
    \begin{equation*}
       \sum_{\vect{\ell}\notin I } \left\| K_{\vect{\ell}} \right\|_{L^2(\mathbb T)}^2 \lesssim_{d, k} (4/\Lambda)^{2(k+1)}\sum_{\vect{\ell}\notin I}w_{\vect{\ell}}^{2r} \|K_{\vect{\ell}}\|_{L^2(\mathbb T)}^2 \lesssim_{d,k} \Lambda^{-2(k+1)} \|P\|_{L^2(Q)}^2 .
    \end{equation*}
    For the non-skipped indices, apply~\eqref{eq: K P} and~\eqref{eq: hl}, we have 
    \begin{equation*}
\begin{aligned}
\sum_{\vect{\ell}\in \{M_{\vect{\ell}} \ge 4R\}} \|h_{\vect{\ell}}\|_{L^2(\mathbb T)}^2 &\lesssim_{d, k} \Lambda^{-2(k+1)} \sum_{\vect{\ell}\in \{M_{\vect{\ell}} \ge 4R\}} w_{\vect{\ell}}^{2(d+1)(k+1)} \|K_{\vect{\ell}}\|^2_{L^2(\mathbb T)} \\ &\lesssim_{d,k} \Lambda^{-2(k+1)} \|P\|_{L^2(Q)}^2 .
\end{aligned}        
    \end{equation*}
    Combining the two groups, we have the approximation error bound~\eqref{eq: err}.
    We now count the width of the $\relu^k$ network. For each $\vect{\ell}\in I$, the coordinate $\varphi_{\vect{\ell}}$ spans $\cO_{d}(w_{\vect{\ell}})$ periods. Thus the spline approximation to $K_{\vect{\ell}}$ uses $\cO_d(w_{\vect{\ell}} M_{\vect{\ell}})$ knots for the jump in the $k$-th derivative and at most an additional $(k+1)$ neurons for a remaining polynomial, which means the width is at most $$\cO_{d}( \sum_{\vect{\ell}\in I} w_{\vect{\ell}} M_{\vect{\ell}}) + (k+1)|I| = \cO_{d, k}( \sum_{\vect{\ell}\in I} w_{\vect{\ell}} M_{\vect{\ell}})  =\cO_{d,k} (R \Lambda \sum_{\vect{\ell}\in I} w_{\vect{\ell}}^{-d}) =\cO_{d,k} (R^d \Lambda), $$
    where the first equality uses $w_{\vect{\ell}}\ge 1$, and $M_{\vect{\ell}}\ge 4R \ge 4$, we have $4 |I|\le \sum_{\vect{\ell}\in I} w_{\vect{\ell}} M_{\vect{\ell}}$.  The last equality uses  
    \begin{equation*}
       \sum_{\vect{\ell} \in \bbZ^{d-1}} w_{\vect{\ell}}^{-d} = \cO_d(R^{d-1}).  
    \end{equation*}
\end{proof}

\subsection{Proof of upper bound}
Using the previous lemma, we can decompose the band dyadically and sum the error from each.
\begin{lemma}\label{lem: sum band}
    Let $R^{\ast} =2^{r^{\ast}}$ for an integer $r^{\ast}\ge 0$. For $f\in H^s(\Omega)$ and $\Lambda_j \ge 1$ at each $j\in [r^{\ast}]$, there exists a shallow $\relu^k$ network $g$ with width 
    \begin{equation*}
        {\rm width}(g) \le 1 + C_{d,k}\sum_{j=0}^{r^{\ast}} 2^{jd}\Lambda_j 
    \end{equation*}
    such that 
    \begin{equation}\label{eq: err bd}
        \|f - g\|_{L^2(\Omega)} \lesssim_{d, k, s} \|f\|_{H^s(\Omega)} \max \left\{ ( R^{\ast} )^{-s}, \max_{0\le j\le r^{\ast}} 2^{-js} \Lambda_j^{-(k+1)}  \right\}.
    \end{equation}
\end{lemma}
\begin{proof}
    Let $\widetilde{f}$ be an extension of $f$ on $\bbR^d$ such that $\|\widetilde{f}\|_{H^s(\bbR^d)} \le 2 \|f\|_{H^s(\Omega)}$. Take a cutoff function $\eta\in C_c^{\infty}(Q)$ and $\eta \equiv 1$ on $\Omega\subset Q$, then let $F$ be the periodization of $\eta \widetilde{f}$. We have $F = f$ on $\Omega$. By rapid decay of $\widehat{\eta}$, we have $\|F\|_{H^s(\mathbb T^d)} \le C_d \|f\|_{H^s(\bbR^d)}$.

    For each $\vect{\xi}\in\bbZ^d$, there is a unique $j = j(\vect{\xi})$ that 
    \begin{equation*}
        2^{j} \le |\vect{\xi}|_{\infty} < 2^{j+1}. 
    \end{equation*}
    We denote $i(\vect{\xi})$ be the first coordinate of $\vect{\xi}$ that equals to $ |\vect{\xi}|_{\infty}$. Let $F_{u , v}$ be the sum of the Fourier modes of $F$ such that $u = j(\vect{\xi})$ and $v = i(\vect{\xi})$. Then by Parseval's identity,  
    \begin{equation}\label{eq: Hs}
       b_{u}^2 = \sum_{v=1}^d \|F_{u, v}\|_{L^2(Q)}^2, \qquad \sum_{u\ge 0} 2^{2 u s} b_u^2 \le C_{d,s} \|f\|_{H^s(\Omega)}^2.  
    \end{equation}
    For $0\le u\le r^{\ast}$, we use the shallow $\relu^k$ network in Lemma~\ref{lem: band} to approximate $F_{u, v}$ with $\Lambda = \Lambda_u$. For $u > r^{\ast}$, we approximate by zero. Let $e_{u, v}$ be the resulting error, indexed by independent random shifts $\tau\in[0, 2\pi]$. Then, for a fixed $v$, and $u\neq u'$, 
    \begin{equation}
        \bbE\aver{e_{u, v}, e_{u', v}} = \aver{\bbE e_{u, v}, \bbE e_{u', v}} = 0. 
    \end{equation}
    This is because the mean error has non-overlapping Fourier support if $u\neq u'$ according to Lemma~\ref{lem: band}. Therefore, by Cauchy-Schwarz, 
    \begin{equation*}
        \bbE \left\| \sum_{u, v} e_{u, v} \right\|^2_{L^2(Q)} \le d \sum_{u, v} \bbE \|e_{u, v}\|_{L^2(Q)}^2 \le C \left(  \sum_{u\le r^{\ast}} \Lambda_u^{-2(k+1)} b_u^2 + \sum_{u > r^{\ast}} b_u^2 \right).
    \end{equation*}
    It means there exists a configuration of the shifts for which the right-hand side is attained. By~\eqref{eq: Hs}, we obtain the desired bound in~\eqref{eq: err bd}. 
\end{proof}
Using the lemma above, we can prove the upper bound for $E_n(s)$.
\begin{theorem}
    Let $d\ge 2$ and $k\ge 1$ be integers. Take $s_{\rm c} = d(k+1)$. For every $s > 0$ and width $n\ge 1$, 
    \begin{equation}\label{eq: main}
        E_n(s) \lesssim_{d, k, s} \begin{cases}
            n^{-s/d}, & 0<s<s_{\rm c},\\
            n^{-(k+1)} (\log(2+n))^{k+1}, & s=s_{\rm c},\\
            n^{-(k+1)}, & s>s_{\rm c}.
        \end{cases}
    \end{equation}
\end{theorem}
\begin{proof}
    Suppose $ \|f\|_{H^s(\Omega)} \le 1$.  Choose $R^{\ast} = 2^{r^{\ast}}$ for a certain integer $r^{\ast} \ge 0$. In Lemma~\ref{lem: sum band}, for each $u\le r^{\ast}$, we choose $\Lambda_u = (2^{r^{\ast} - u})^{s/(k+1)}$, then we obtain the error bound as 
    \begin{equation*}
        \|f  - g\|_{L^2(\Omega)} \lesssim_{d,k,s} (R^{\ast})^{-s}.
    \end{equation*}
    By Lemma~\ref{lem: sum band}, the total width is 
    \begin{equation*}
        \sum_{0\le u\le r^{\ast}} 2^{u d} \Lambda_u = (R^{\ast})^{s/(k+1)} \sum_{0\le u\le r^{\ast}} 2^{u(d - s/(k+1))} \asymp_{d,k,s}\begin{cases}
            (R^{\ast})^d,\quad &s < s_{\rm c}, \\
            (R^{\ast})^d (1 + \log_2 R^{\ast}),\quad &s = s_{\rm c}, \\
            (R^{\ast})^{s/(k+1)},\quad &s > s_{\rm c}.
        \end{cases}
    \end{equation*}
    For each case, we choose the largest $R^{\ast}$ such that the width is at most $n$. Then for $s < s_{\rm c}$, we obtain $E_n(s)\lesssim_{d,k,s} n^{-s/d}$, and for $s > s_{\rm c}$, $E_n(s)\lesssim_{d,k,s} n^{-(k+1)}$. At the critical case $s = s_{\rm c}$, we have 
   \begin{equation*}
       1 + \log_2 R^{\ast} \asymp_{d,k,s} \log(2 + n).
   \end{equation*} 
   Then, $ (R^{\ast})^{-s_{\rm c}} = (R^{\ast})^{-d(k+1)} \asymp_{d,k,s} ( \log(2+n)/n )^{k+1} $. 
\end{proof}

\section{Lower bound}\label{sec: lo}
We first consider the simple case $s > s_{\rm c}$, where the lower bound can be realized from one-dimensional polynomial approximation. 
\begin{lemma}
    For every $n\ge 1$, 
    \begin{equation*}
    \inf_{g\in\Sigma_n^k(\R^d)}\|x_1^{k+1} - g\|_{L^2(\Omega)} \gtrsim_{d,k} (n+1)^{-(k+1)}.
\end{equation*}
\end{lemma}

\begin{proof}
For any shallow $\relu^k$ network $g\in\Sigma_n^k(\R^d)$, we take a cube inside $\Omega$ of side length $L$ with sides parallel to the axes. Then along any line segment parallel to the $x_1$ axis, the spline knots of $g$ define $n$ hyperplanes that can divide the line segment into at most $n+1$ intervals.   

On interval $[a,a+h]$, the substitution $x_1=a+ h t$ gives
\begin{equation*}
 \inf_{P \in \Pi_k} \int_a^{a+h}  | x_1^{k+1} - P(x_1) |^2 d x_1
 = h^{2k+3} \dist_{L_2(0,1)}(t^{k+1},\Pi_k)^2,
\end{equation*}
where $\Pi_k$ is the set of polynomials of degree at most $k$. The right-hand side distance is strictly positive. The $(n+1)$ interval lengths sum to
$L$. By Jensen's inequality, 
$$\sum_{i=1}^{n+1} h_i^{2k+3} \ge L^{2k+3}(n+1)^{-2(k+1)},\qquad h_1 +\cdots + h_{n+1}= L. $$
Therefore, integrating over the rest of the coordinates, we obtain 
\begin{equation*}
    \inf_{g\in\Sigma_n^k(\R^d)}\|x_1^{k+1} - g\|_{L^2(\Omega)} \gtrsim_{d,k} (n+1)^{-(k+1)}.
\end{equation*}
\end{proof}
This implies that the estimate of $E_n(s)$ is sharp for $s>s_c$. Next, we prove the lower bound for $s < s_c$. Given the shallow $\relu^k$ network, if we can find a test function $\phi\neq 0$ (may depends on $g$) such that 
\begin{equation}\label{eq: orth}
    \int_{\Omega} \phi(\vect{x}) g(\vect{x}) d\vect{x} = 0, 
\end{equation}
then Cauchy-Schwarz gives
\begin{equation*}
    \|f - g\|_{L^2(\Omega)} \ge \frac{\left| \int_{\Omega} f(\vect{x}) \phi(\vect{x}) d\vect{x} \right|}{\|\phi\|_{L^2(\Omega)}},
\end{equation*}
which gives a lower bound. In the subsequent section, we construct $\phi$ using Radon inversion. 

\subsection{Lower bound by Radon inversion}
Let $\Theta = \mathbb{S}^{d-1}\times [-1, 1]$ and $\sigma$ be the normalized surface measure on the sphere $\mathbb{S}^{d-1}$. For a unit normal vector $\vect{u}\in \mathbb{S}^{d-1}$ and a bias $b\in\bbR$, define
\begin{equation*}
    (\cT \phi)(\vect{u}, b) = \int_{\Omega} \frac{(\vect{u}\cdot \vect{x} - b)_{+}^k }{k!} \phi(\vect{x}) d\vect{x}. 
\end{equation*}
The knots of a shallow $\relu^k$ network $g\in  \Sigma_n^k(\bbR^d)$ defines $n$ hyperplanes, which intersect $\Omega$ at most $n$ times. The non-intersecting neurons yield a polynomial of degree at most $k$. Therefore,  we can write 
\begin{equation*}
    \int_{\Omega} g(\vect{x}) \phi(\vect{x}) d\vect{x} = \sum_{i=1}^{n} a_i (\cT \phi)(\vect{u}^{(i)}, b_i) + \int_{\Omega} P(\vect{x}) \phi(\vect{x}) d\vect{x},
\end{equation*}
where $\deg P\le k$. To impose~\eqref{eq: orth}, we need $\cT\phi$ vanishes at each $(\vect{u}^{(i)}, b_i)\in\Theta$ if $a_i\neq 0$ and also $\phi\perp \Pi_k$. 

Let $\cR$ denote the standard Radon transform:
\begin{equation*}
(\cR \phi)(\vect{u}, b) = \int_{\vect{u}\cdot \vect{x} = b} \phi(\vect{x}) dS_{\vect{x}},
\end{equation*}
where $dS_{\vect{x}}$ is the usual Euclidean measure on a hyperplane. After applying zero extension to $\phi$ outside $\Omega$, 
\begin{equation*}
    (\cT \phi)(\vect{u}, b) = \int_b^{\infty} \frac{(p - b)^{k}}{k!} (\cR \phi)(\vect{u}, p) dp,\qquad (-\partial_b)^{k+1} \cT\phi = \cR \phi. 
\end{equation*}
To solve $\cT \phi = V$, we need to find $\phi$ supported on the ball $\Omega$ such that $G = \cR\phi = (-\partial_b)^{k+1} V$. The symmetry of flipping a hyperplane $(\vect{u}, b)\mapsto (-\vect{u}, -b)$ gives compatibility conditions $G(-\vect{u}, -b) = G(\vect{u}, b)$ and $V(-\vect{u}, -b) = (-1)^{k+1} V(\vect{u}, b)$. However, inverting the Radon transform needs additional moment conditions. We recall Ramm's theorem~\cite[Theorem 1]{ramm1995radon} for inversion in $L^2$ space.  Schwarz class is considered in~\cite{helgason1965radon, ludwig1966radon}.

\begin{theorem}[Ramm]\label{thm: ramm}
Denote $B_R$ as the ball of radius $R$ in $\bbR^d$. Let $G$ be continuous on $\mathbb{S}^{d-1}\times \bbR$. There is a unique $L^2$ function $\phi$ supported on $\overline{B_R}$, and satisfies $\cR \phi = G$ if and only if 
    \begin{enumerate}
        \item $G(-\vect{u}, -b) = G(\vect{u}, b)$.
        \item For each $\ell \ge 0$, $ \int b^{\ell} G(\vect{u}, b) d b$
        is a homogeneous polynomial of degree $\ell$ restricted on the sphere $\bbS^{d-1}$.
        \item $G$ vanishes for $|b|\ge R$, and $$\int_{\bbS^{d-1}} \|G(\vect{u},\cdot)\|_{H^{(d-1)/2}(\bbR)}^2 d\sigma(\vect{u}) < \infty$$
    \end{enumerate}
    Moreover, 
    \begin{equation*}
        \|\phi\|_{L^2(B_R)}^2 \lesssim_{d,R} \int_{\bbS^{d-1}} \|G(\vect{u},\cdot)\|_{H^{(d-1)/2}(\bbR)}^2 d\sigma(\vect{u}).
    \end{equation*}
\end{theorem}

Let $s_{\ast} = k + \frac{d+1}{2}\le s_{\rm c}$ and $D=2d(k+2)$. For $(\vect{u}, b)\in\Theta$, we consider the new coordinates 
\begin{equation}\label{eq: coord}
    \vect{\theta} = (\arccos(u_1),\cdots, \arccos(u_{d-1}))\in \mathbb{T}^{d-1},\qquad t = \arccos(b)\in\mathbb{T}. 
\end{equation}
To construct an admissible $V$. We define the linear mapping $\cJ: C^{\infty}(\mathbb{T}^{d-1}\times \mathbb{T})\to C(\Theta)$ such that each Fourier mode $\psi_{\vect{\nu}, m} =e^{{\rm i}(\vect{\nu}\cdot \vect{\theta} + m t)}$, $(\vect{\nu}, m)\in \bbZ^{d-1}\times \bbZ$,  is mapped as follows. 
\begin{equation*}
    ( \cJ(\psi_{\vect{\nu}, m}) ) (\vect{u}, b) = \begin{cases}
        u_d^2 \sin^{2D+1}(t) \cos(mt) \displaystyle\prod_{i=1}^{d-1} \cos(\nu_i \theta_i),\quad &m + \sum_{i=1}^{d-1} \nu_i \equiv k+1 \pmod{2}, \\
        0,\quad &\text{otherwise}.
    \end{cases}
\end{equation*}
For $|b|>1$, we extend above by zero. The factor $\sin^{2D+1}(t)$ ensures sufficient regularity for this extension. The product of cosines in the above $\cJ(e^{{\rm i}(\vect{\nu}\cdot \vect{\theta} + m t)})$ is constructed by symmetrization of sign flipping and antipodal shifting, that is, 
\begin{equation*}
   \frac{1}{2^{d+1}} \sum_{\substack{ \vect{\eps} \in \{-1, 1\}^{d-1}\\ \eta \in \{-1, 1\} } } \exp\left( {\rm i}( \vect{\nu} \cdot ( \vect{\eps}  \odot \vect{\theta}  )  + m \eta  t  ) \right) +  (-1)^{k+1} \exp\left( {\rm i}( \vect{\nu} \cdot  (\vect{\eps}  \odot \vect{\theta} + \pi \mathbf{1} ))  + m (\eta  t + \pi)  ) \right) .
\end{equation*}
The factor $(-1)^{k+1}$ is added to satisfy the compatibility $V(-\vect{u}, -b) = (-1)^{k+1} V(\vect{u}, b)$. 

The following lemma solves $\cT\phi = V = \cJ(U)$ by verifying the conditions of Theorem~\ref{thm: ramm} when we restrict the frequencies of $U$ to $\Gamma$:
\begin{equation}\label{eq: gamma}
    \Gamma = \{ (\vect{\nu}, m): |m| \ge |\vect{\nu}|_1 + 2D + 3 - k \}.
\end{equation}
\begin{lemma}\label{lem: invert}
    Let $U\in C^{\infty}(\mathbb{T}^{d-1}\times \mathbb{T})$ with Fourier support in $\Gamma$. Then there exist $\phi_U\in L^2(\Omega)$ such that $\phi_U\perp \Pi_k$ and 
    \begin{equation*}
        \cT \phi_U = \cJ(U) \quad \text{pointwise on }\Theta,\qquad \|\phi_U\|_{L^2(\Omega)} \lesssim_{d,k} \|U\|_{s_{\ast}}, 
    \end{equation*}
    where
    \begin{equation*}
        \|U\|_{s_{\ast}}^2 := \sum_{(\vect{\nu}, m)\in\bbZ^{d-1}\times \bbZ} (1 + |m|)^{2s_{\ast}} |\widehat{U}(\vect{\nu}, m)|^2.
    \end{equation*}
\end{lemma}

\begin{proof}
    Let $G_U = (-\partial_b)^{k+1} \cJ(U)$. We first invert the Radon transform $\cR\phi_U = G_U$ by Ramm's theorem. The condition $G_U(-\vect{u}, -b) = G_U(\vect{u}, b)$ is guaranteed by the symmetrization in $\cJ(U)$. We still need to check the moments and the $H^{(d-1)/2}$ norm in $b$.

    Let the moments
    \begin{equation}\label{eq: mom}
        M_{\ell} (\vect{u}) = \int_{-1}^1 b^{\ell} G_U(\vect{u}, b) db. 
    \end{equation}
    Then, using integration by parts, we have 
    \begin{equation*}
           M_{\ell} (\vect{u})  = 0,\quad 0\le \ell \le k,\qquad M_{\ell}(\vect{u}) = \frac{\ell!}{(\ell - k-1)!} \int_{-1}^1 b^{\ell  - k - 1} \cJ(U)(\vect{u}, b) db,\quad \ell \ge k+1.
    \end{equation*}
    Due to linearity, we only need to check the moments for individual Fourier modes. Fix $\ell$, let $(\vect{\nu}, m)\in\Gamma$, and use $b=\cos(t)$, 
    \begin{equation*}
    \begin{aligned}
        & \int_{-1}^1 b^{\ell  - k - 1}  ( \cJ(e^{{\rm i}(\vect{\nu}\cdot \vect{\theta} + m t)}) ) (\vect{u}, b) db  \\
        &=  u_d^2 \displaystyle\prod_{i=1}^{d-1} \cos(\nu_i \theta_i)  \int_{0}^{\pi} \cos(t)^{\ell  - k - 1}  \sin^{2D+2}(t) \cos(mt) dt. 
    \end{aligned}
    \end{equation*}
    The factor $\cos(t)^{\ell  - k - 1}  \sin^{2D+2}(t)$ is a polynomial of $\cos(t)$ of degree $\ell -k - 1 + (2D+2) = 2D + \ell - k + 1$. The orthogonality of cosine modes needs $|m| \le 2D + \ell - k + 1$ for a nonzero outcome. On $\Gamma$, only a finite number of $(\vect{\nu}, m)$ satisfy this. 

    Given $|m| \le 2D + \ell - k + 1$, the other factor $ u_d^2 \prod_{i=1}^{d-1} \cos(\nu_i \theta_i) $ is a polynomial in $\vect{u}$ of degree $p = |\vect{\nu}|_1 + 2 \le |m| - 2D + k - 1\le \ell$. Then the evenness of $G$ in $\vect{u}$ ensures that only the terms of degrees $p, p-2, p-4, \dots$ are retained. When restricting on the sphere, each term of degree $a$ is multiplied by $( \sum_{i=1}^d u_i^2 )^{(p - a)/2}$, which yields a homogeneous polynomial of degree $p\le \ell$.   

    Next, we check the $H^{(d-1)/2}$ norm of $G_U$ in $b$. Using $G_U = (-\partial_b)^{k+1} \cJ(U)$, 
    \begin{equation*}
        \|G_U(\vect{u},\cdot)\|_{H^{(d-1)/2}(\bbR)}^2 \le \|\cJ(U) (\vect{u},\cdot)  \|_{H^{s_{\ast}}(\bbR)}^2,\qquad s_{\ast} = \frac{d-1}{2} + (k+1) = k + \frac{d+1}{2}. 
    \end{equation*} 
    For a $2\pi$-periodic $v(t)$, let $F(b) = \sin^{2D+1}(t) v(t)$ for $t\in(0,\pi)$ where $b = \cos(t)$, and extend by zero for $|b|>1$. Using $\partial_b = -( \sin(t) )^{-1} \partial_t$, 
    \begin{equation*}
    \left| F^{(r)}(b) \right| \lesssim_{d,k} \sin^{2D+1 - 2r}(t) \sum_{j=0}^{r} |\partial_t^{(j)}v(t)|,\qquad t\in(0,\pi).  
    \end{equation*}
    For $0\le r\le 2 s_{\rm c}$, $2D+1 - 2r \ge 2D+1-4 s_{\rm c} = 4d(k+2) + 1 - 4 d(k+1) = 4d+1 > 0$. Thus, the derivatives $F^{(r)}$, $0\le r\le 2 s_{\rm c}$, at the endpoints are still zero. Then, 
    \begin{equation*}
        \|F^{(r)}\|_{L^2(\bbR)}^2 \lesssim_{d,k} \int_{0}^{\pi}\sum_{j=0}^{r} |v^{(j)}(t)|^2 \sin^{2(2D+1 - 2r)}(t) dt = \cO_{d,k}(\|v\|_{H^r(\mathbb T)}^2).
    \end{equation*}
    Summing over $r$ and using interpolation of Sobolev spaces gives 
    \begin{equation}\label{eq: F}
        \|F\|_{H^q(\bbR)} \lesssim_{d,k} \|v\|_{H^q(\mathbb T)},\qquad 0\le  q\le 2 s_{\rm c}. 
    \end{equation}
    Expand $U$ into its Fourier series 
    \begin{equation*}
        U(\vect{\theta}, t) = \sum_{(\vect{\nu}, m)\in\Gamma} \widehat{U}(\vect{\nu}, m) e^{{\rm i}(\vect{\nu}\cdot \vect{\theta} + m t)}. 
    \end{equation*}
    We have 
    \begin{equation*}
        \cJ(U) = u_d^2 \sin^{2D+1}(t) \sum_{(\vect{\nu}, m)\in\Gamma} \widehat{U}(\vect{\nu}, m) \cos(mt) \displaystyle\prod_{i=1}^{d-1} \cos(\nu_i \theta_i).
    \end{equation*}
    Apply~\eqref{eq: F} at $q=s_{\ast}$ with $d\sigma = C_d d\vect{u}'/|u_d|$ on the hemisphere, $d\vect{u}' = \prod_{i=1}^{d-1}\sin\theta_i d\vect{\theta}$, 
    \begin{equation*}
    \begin{aligned}
        \int_{\bbS^{d-1}} \|\cJ(U)\|_{H^{s_{\ast}}(\bbR)}^2 d\sigma &\lesssim_{d,k} \int_{|\vect{u}'| < 1} |u_d|^3 \left\|\sum_{(\vect{\nu}, m)\in\Gamma} \widehat{U}(\vect{\nu}, m) \cos(m\,\cdot) \displaystyle\prod_{i=1}^{d-1} \cos(\nu_i \theta_i)\right\|_{H^{s_{\ast}}(\mathbb T)}^2 d\vect{u}' \\
        &\lesssim_{d,k} \int_{{\mathbb T}^{d-1}} \left\|\sum_{(\vect{\nu}, m)\in\Gamma} \widehat{U}(\vect{\nu}, m) \cos(m\,\cdot) \displaystyle\prod_{i=1}^{d-1} \cos(\nu_i \theta_i)\right\|_{H^{s_{\ast}}(\mathbb T)}^2 d\vect{\theta} \\
        &\lesssim_{d,k} \sum_{(\vect{\nu}, m)\in\Gamma} (1+|m|^2)^{s_{\ast}}|\widehat{U}(\vect{\nu}, m)|^2. 
    \end{aligned}
    \end{equation*}
    The last inequality uses Parseval's identity. By Theorem~\ref{thm: ramm}, there is a unique $\phi_U\in L^2(\Omega)$ with zero extension that $\cR \phi_U = G_U$ and 
    \begin{equation*}
        \|\phi_U\|_{L^2(\Omega)} \lesssim_{d,k} \|U\|_{s_{\ast}}.
    \end{equation*}
It is now known that along almost every direction $\vect{u}$, $\partial_b^{k+1}(  \cT \phi_U - \cJ(U) ) = 0$ in distribution sense, the difference is a polynomial in $b$ of degree at most $k$. Because both terms vanish for $b>1$, the polynomial must vanish identically. Since $\phi_U\in L^2(\Omega)\subset L^1(\Omega)$, dominated convergence gives the continuity of $\cT\phi_{U}$. As $\cJ(U)$ is also continuous, we must have $\cT \phi_U = \cJ(U)$ pointwisely. Lastly, the moments~\eqref{eq: mom} can be rewritten as
\begin{equation*}
    M_{\ell}(\vect{u}) = \int_{\Omega} (\vect{u}\cdot \vect{x})^{\ell} \phi_U(\vect{x}) d\vect{x} = 0,\qquad 0\le \ell\le k.  
\end{equation*}
Thus $\phi_U\perp \Pi_k$.
\end{proof}
In the following lemma, we prove the lower bound for $s < s_{\rm c}$.
\begin{lemma}
For each sufficiently large frequency $\omega\equiv k+1 \; (\mathrm{mod}\,2)$, there exists a real-valued function $f_{\omega}$ such that for $s\in (0, s_{\rm c})$, 
\begin{equation*}
    \|f_{\omega}\|_{H^s(\Omega)} \lesssim_{d,k,s} \omega^{s + s_{\ast}},\qquad \inf_{g\in \Sigma_n^k(\bbR^d)} \|f_{\omega} - g\|_{L^2(\Omega)} \gtrsim_{d,k} \omega^{s_{\ast}},\qquad n \asymp_{d,k} \omega^d.
\end{equation*}
\end{lemma}

\begin{proof}
Choose $\omega\equiv k+1 \; (\mathrm{mod}\,2)$ large enough and let $U_{\omega} = \cos(\omega t)$, which consists of two Fourier modes $(\mathbf{0}, \pm\, \omega)\in\Gamma$ once $\omega > 2 (2D+3-k)$.  Then 
\begin{equation*}
    \cJ(U_{\omega})(\vect{u}, b) = u_d^2 \sin^{2D+1}(t) \cos(\omega t),
\end{equation*}
where $b=\cos t$ and we extend $\cJ(U_{\omega})$ by zero for $|b|>1$. Apply Lemma~\ref{lem: invert}, and we set $f_{\omega}\in L^2(\Omega)$ as the solution to 
\begin{equation*}
    \cT f_{\omega} = \cJ(U_{\omega}). 
\end{equation*}
Using the Fourier slice Theorem, we have 
\begin{equation}\label{eq: fst}
    (2\pi)^{(d-1)/2} \widehat{f}_{\omega}(\tau \vect{u}) = (-{\rm i} \tau)^{k+1} \widehat{  \cJ(U_{\omega}) }(\vect{u},\tau),
\end{equation}
where $\widehat{  \cJ(U_{\omega}) }$ denotes the unitary Fourier transform on $b$ variable. Thus, 
\begin{equation*}
    \|f_{\omega}\|^2_{H^q(\bbR^d)} \asymp_{d} \int_{\bbS^{d-1}\times \bbR} (1+\tau^2)^q |\tau|^{2 s_{\ast}} |  \widehat{  \cJ(U_{\omega}) }(\vect{u},\tau) |^2 d\sigma d\tau. 
\end{equation*}
Setting $q=0$ and $q=s$ gives 
\begin{equation*}
    \|f_{\omega}\|_{L^2(\bbR^d)} \asymp_{d,k} \omega^{s_{\ast}},\qquad \|f_{\omega}\|_{H^s(\bbR^d)} \asymp_{d,k,s} \omega^{s + s_{\ast}}.
\end{equation*}
For a fixed shallow $\relu^k$ network $g\in  \Sigma_n^k(\bbR^d)$ which consists of at most $n$ hyperplanes determined by the nodes $(\vect{u}^{(i)}, b_i)\in\Theta$, $i=1,\dots, n$. As mentioned earlier, we need $\cT f_{\omega}$ to vanish on these nodes. Next, we describe how to modify $f_{\omega}$ slightly to satisfy this.  

Let $Y$ be the set of symmetrized nodes $(\vect{u}^{(i)}, b_i)\in\Theta$, $i=1,\dots, n$, then $\textrm{card}(Y) \le 2^{d+1}n$. We choose $M\asymp_d \omega^d$ distinct Fourier modes with frequencies in the $\bbZ^d$ lattice $S = \{1, \dots, \lfloor \omega/(4d) \rfloor\}^d$. Then, we construct vector-valued functions, 
\begin{equation*}
    \vect{V}(\vect{x}) = (e^{{\rm i} \vect{\lambda_j}\cdot \vect{x}})_{j=1}^M. 
\end{equation*}
Denote $\mathcal{P}_Y$ the orthogonal projection matrix onto $\text{span} \{ \vect{V}(\vect{p}) \,:\, \vect{p}\in Y \}^{\perp}$. Then 
\begin{equation}\label{eq: proj}
    H_Y(\vect{x}) := M^{-1}  \vect{V}(\vect{x})^{\ast} \cP_Y \vect{V}(\vect{x}) = M^{-1} \|\cP_Y \vect{V}(\vect{x})  \|^2  
\end{equation}
is a trignometric polynomial with frequencies as $$\vect{\lambda_i} - \vect{\lambda_j}\in [-\lfloor \omega/(4d) \rfloor, \lfloor \omega/(4d) \rfloor],\qquad 1\le i,j\le M.$$ The definition of $\cP_Y$ shows $H_Y|_Y = 0$. Moreover, using $\|\vect{V}(\vect{x}) \|_2^2 = M$, we have 
\begin{equation*}
   0\le  H_Y \le 1, \qquad \|1 - H_Y\|_{L^2(\mathbb T^d)}^2 \le \int_{{\mathbb T}^d} (1- H_Y) d\vect{x} = 1 - M^{-1} {\rm tr}(\cP_Y) \le {\rm card}(Y)/M.
\end{equation*}
We take the modified $U = U_{\omega} H_Y$, which now vanishes on $Y$. The frequencies in $U$ satisfy $|\nu|_1 \le (d-1) \omega / (4d) < \omega / 4$. The frequency in $t$ is within $\omega/(4d)$ of $\pm\, \omega$. Thus, $U$ has its Fourier support in $\Gamma$ because we have
\begin{equation*}
    \omega - \frac{\omega}{4d} > \frac{\omega}{4} + 2D + 3 -k.
\end{equation*}
Apply Lemma~\ref{lem: invert} to $U$, let $\phi_U$ be the solution to $\cT\phi_U = \cJ(U)$ with zero extension, then by the linearity, 
\begin{equation*}
    \| \phi_U - f_{\omega} \|_{L^2(\Omega)} \lesssim_{d,k} \|U_{\omega}(1 - H_Y)\|_{s_{\ast}} \lesssim_{d,k} \omega^{s_{\ast}} \|1 - H_Y\|_{L^2({\mathbb T}^d)} \lesssim_{d,k} \omega^{s_{\ast}}\sqrt{n/M}.
\end{equation*}
For $n\asymp_{d,k} \omega^d $ with a sufficiently small constant, we can make the right-hand side $\le \frac{1}{2} \|f_{\omega}\|_{L^2(\Omega)}$. Therefore, we have $\|\phi_U\|_{L^2(\Omega)}\le \frac{3}{2}\|f_{\omega}\|_{L^2(\Omega)}$ and $\int_{\Omega} \phi_U f_{\omega} \ge \frac{3}{8}\|f_{\omega}\|_{L^2(\Omega)}^2$, 
\begin{equation*}
\begin{aligned}
    \|f_{\omega} - g\|_{L^2(\Omega)} \ge \frac{\left| \int_{\Omega} f_{\omega}(\vect{x}) \phi_U(\vect{x}) d\vect{x} \right|}{\|\phi_U\|_{L^2(\Omega)}} &\ge \frac{1}{4}\|f_{\omega}\|_{L^2(\Omega)} \asymp_{d,k}\omega^{s_{\ast}}.
\end{aligned}
\end{equation*}
\end{proof}
To prove the lower bound, we take $n\asymp_{d,k} \omega^d$ in the above lemma, and 
\begin{equation*}
    E_n(s) \gtrsim_{d,k} \frac{ \inf_{g\in \Sigma_{n}^k(\bbR^d)}\|f_{\omega} - g\|_{L^2(\Omega)}}{\|f_{\omega}\|_{H^s(\Omega)}} \asymp_{d, k, s} n^{-s/d}.
\end{equation*}

\subsection{Lower bound at critical index}\label{sec: gpt}
At $s=s_{\rm c}$, our earlier Radon inversion still applies, but we can only obtain $n^{-s/d} = n^{-(k+1)}$ as the lower bound, leaving a logarithmic gap from the upper bound. In this section, we will recover the logarithmic factor by constructing a radial target function with $J$ frequencies and prove a lower bound of order $(J/n)^{k+1}$. 

For a finite signed measure $\gamma$ on $\Theta$, let
\begin{equation*}
    ( \cS \gamma )(\vect{x}) = \int_{\Theta} \frac{(\vect{u}\cdot \vect{x} - b)_{+}^k }{k!} d\gamma(\vect{u}, b).
\end{equation*}
Let $\beta = s_{\rm c} - s_{\ast} = (d-1)(k+1/2)$. Set $t =\arccos(b)$ as in the previous section. We define 
\begin{equation}\label{eq: a}
    a_{\vect{\omega}} (b) := \frac{\mathsf{c}  (1-b^2)^{D} }{\sqrt{J}} \sum_{j=1}^J \omega_j^{-\beta} \cos(\omega_j t)\quad (|b|<1), \qquad  a_{\vect{\omega}} (b)  = 0\quad (|b|\ge 1).
\end{equation}
We let $f_{\vect{\omega}} = \cS (a_{\vect{\omega}} d\sigma d b) $. The following lemma shows $f_{\vect{\omega}}\in H^{s_{\rm c}}(\Omega)$, and we normalize by choosing the constant $\mathsf{c} > 0$ small enough.
\begin{lemma}\label{lem: norm}
    For $\mathsf{c} > 0$ sufficiently small (depending on $d, k$ only), $f_{\vect{\omega}}$ is a real-valued radial polynomial on $\Omega$ with 
    \begin{equation*}
        \|f_{\vect{\omega}}\|_{H^{s_{\rm c}}(\Omega)} \le 1.
    \end{equation*}
\end{lemma}

\begin{proof}
The integration over $b$ ranges from $-1$ to $\vect{u}\cdot \vect{x}$, and $\cos(\omega_j t)$ is a polynomial of $b=\cos(t)$, thus the resulting integral over $b$ is a polynomial of $\vect{u}\cdot \vect{x}$. Then after an integration on $\bbS^{d-1}$, we obtain a radial polynomial. 

For the $H^{s_{\rm c}}$ norm, we notice that $(1-b^2)^D = \sin^{2D}(t)$, $\partial_b = -(\sin t)^{-1} \partial_t$, and use the orthogonality of distinct cosines on $\mathbb T$, 
\begin{equation*}
    \|  a_{\vect{\omega}} \|_{H^{\beta}(\bbR)}^2 \lesssim_{d, k} \frac{\mathsf{c}^2}{J} \sum_{j=1}^J \omega_j^{-2\beta} (1 + \omega_j^2)^{\beta} \lesssim_{d, k} \mathsf{c}^2.  
\end{equation*}
Meanwhile, we pick a bump function $\eta$ supported on $|\vect{x}| < 2$ and equal to one on $\Omega$, then 
\begin{equation*}
    \|\eta \cS a_{\vect{\omega}} \|_{H^{s_{\rm c}}} \lesssim_{d, k} \|a_{\vect{\omega}}\|_{H^{\beta}(\bbR)}.
\end{equation*}
This is because for a multi-index $\alpha$ with $j = |\alpha|_1 \ge k+1$, which consumes all powers on the $\relu^k$ part, 
\begin{equation*}
    \partial_{\vect{x}}^{\alpha} (\cS a_{\vect{\omega}}) (\vect{x}) = \int_{\bbS^{d-1}} \vect{u}^{\alpha} (\partial_b^{j-k-1} a_{\vect{\omega}})(\vect{u}\cdot \vect{x}) d\sigma(\vect{u}). 
\end{equation*}
By Fourier transform, we split
\begin{equation*}
\begin{aligned}
   &(\partial_b^{j-k-1} a_{\vect{\omega}})(\vect{u}\cdot \vect{x}) = \frac{1}{\sqrt{2\pi}}\int_{\bbR} ({\rm i}\tau)^{j-k-1} \widehat{a_{\vect{\omega}}}(\tau) e^{i(\vect{u}\cdot \vect{x}) \tau } d\tau  \\
    &= \frac{1}{\sqrt{2\pi}}\int_{-1}^1 ({\rm i}\tau)^{j-k-1} \widehat{a_{\vect{\omega}}}(\tau) e^{i(\vect{u}\cdot \vect{x}) \tau } d\tau + \frac{1}{\sqrt{2\pi}}\int_{|\tau|>1} ({\rm i}\tau)^{j-k-1} \widehat{a_{\vect{\omega}}}(\tau) e^{i(\vect{u}\cdot \vect{x}) \tau } d\tau.
\end{aligned}
\end{equation*}
By Cauchy-Schwarz, the first part gives 
\begin{equation*}
\left| \int_{\bbS^{d-1}} \vect{u}^{\alpha} \frac{1}{\sqrt{2\pi}}\int_{-1}^1 ({\rm i}\tau)^{j-k-1} \widehat{a_{\vect{\omega}}}(\tau) e^{i(\vect{u}\cdot \vect{x}) \tau } d\tau  d\sigma(\vect{u}) \right| \lesssim_{d,k} \|a_{\vect{\omega}}\|_{L^2(\bbR)}.
\end{equation*}
For the second part, use polar coordinates $\vect{\xi} = \tau \vect{u}$ and assume $\tau > 1$, we let 
\begin{equation*}
\begin{aligned}
F(\vect{x}) := &\int_{\bbS^{d-1}} \vect{u}^{\alpha} \frac{1}{\sqrt{2\pi}}\int_{\tau>1} ({\rm i}\tau)^{j-k-1} \widehat{a_{\vect{\omega}}}(\tau) e^{i(\vect{u}\cdot \vect{x}) \tau } d\tau  d\sigma(\vect{u}) \\
&= \frac{1}{\sqrt{2\pi}|\bbS^{d-1}|} \int_{|\vect{\xi}|>1} \left(\frac{\vect{\xi}}{|\vect{\xi}|}\right)^{\alpha} ({\rm i}|\vect{\xi}|)^{j-k-1} \widehat{a_{\vect{\omega}}}(|\vect{\xi}|
) e^{i(\vect{\xi}\cdot \vect{x}) } |\vect{\xi}|^{-(d-1) } d\vect{\xi},
\end{aligned}
\end{equation*}
The above form is a Fourier transform of the following
\begin{equation*}
    \widehat{F}(\tau \vect{u}) = \frac{(2\pi)^{(d-1)/2}}{|\bbS^{d-1}|} \vect{u}^{\alpha} ({\rm i}\tau)^{j-k-1} \widehat{a_{\vect{\omega}}}(\tau) \tau^{-(d-1)}.
\end{equation*}
Therefore, 
\begin{equation*}
    \|F\|_{L^2(\bbR^d)}^2 \lesssim_{d} \int_1^{\infty} |\tau^{j-k-1} \widehat{a_{\vect{\omega}}}(\tau) \tau^{-(d-1)} |^2 \tau^{d-1} d\tau \asymp_d \int_1^{\infty} \tau^{2(j-k-1) - (d-1)} |\widehat{a_{\vect{\omega}}}(\tau)|^2 d\tau.  
\end{equation*}
Similarly, we derive the same bound for $\tau < -1$. At $j=s_{\rm c}$, we have the right-hand side's exponent as $2(s_{\rm c} - k - 1) - (d-1) = 2\beta$, which gives the bound as $\|a_{\vect{\omega}}\|_{H^{\beta}(\bbR)}^2$.
\end{proof}

We reuse the previous idea by finding a test function. A shallow $\relu^k$ network can be written as
\begin{equation*}
    g = \cS \gamma_g + P, 
\end{equation*}
where $\gamma_g$ consists of at most $n$ atoms $(\vect{u}^{(i)}, b_i)\in\Theta$ and $\deg P\le k$. By Lemma~\ref{lem: norm}, we can find $\mathsf{c}$ to make $\|f_{\vect{\omega}}\|_{L^2(\Omega)} \le \|f_{\vect{\omega}}\|_{H^{s_{\rm c}}(\Omega)} \le 1$. It suffices to consider the case that $\|f_{\vect{\omega}} - g\|_{L^2(\Omega)}\le 1$. Otherwise the lower bound is proved automatically. Then, such a shallow network satisfies $\|g\|_{L^2(\Omega)} \le 2$. 

Let $Y\subset {\mathbb T}^{d-1}\times {\mathbb T}$ be the set of symmetrized nodes of $g$ (see~\eqref{eq: coord}) and suppose $U$ vanishes on $Y$, we split 
\begin{equation*}
    U = U_{\Gamma} + U_{\Gamma^{\complement}}
\end{equation*}
which are the projections onto the Fourier supports $\Gamma$ and $\Gamma^{\complement}$ as in~\eqref{eq: gamma}. Then by Lemma~\ref{lem: invert}, 
\begin{equation*}
    \int_{\Theta} a_{\vect{\omega}} \cJ(U_{\Gamma}) d\sigma db - \sum_{i=1}^{n} a_i \cJ(U_{\Gamma})(\vect{u}^{(i)}, b_i) = \int_{\Omega} (f_{\vect{\omega}} - g) \phi_{U_{\Gamma}},\qquad \|\phi_{U_{\Gamma}}\|_{L^2(\Omega)}\le C \|U_{\Gamma}\|_{s_{\ast}}.
\end{equation*}
Then by linearity and $\cJ(U)$ vanishes on $Y$, 
\begin{equation*}
\begin{aligned}
    \left| \int_{\Theta} a_{\vect{\omega}} \cJ(U) d\sigma db \right| &= \left| \int_{\Theta} a_{\vect{\omega}} \cJ(U) d\sigma db - \sum_{i=1}^{n} a_i \cJ(U)(\vect{u}^{(i)}, b_i) \right|\\
    &\le  C \|f_{\vect{\omega}} - g\|_{L^2(\Omega)} \|U\|_{s_{\ast}} \\
    &\quad +  \left|  \sum_{i=1}^n a_i \cJ(U_{\Gamma^{\complement}})(\vect{u}^{(i)}, b_i) \right| +  \left| \int_{\Theta} a_{\vect{\omega}} \cJ(U_{\Gamma^{\complement}}) d\sigma db \right|.
\end{aligned}
\end{equation*}
Therefore, we have a lower bound 
\begin{equation*}
      \|f_{\vect{\omega}} - g\|_{L^2(\Omega)}  \ge \frac{ {\rm Re} \int_{\Theta} a_{\vect{\omega}} \cJ(U) d\sigma db -  \left|  \sum_{i=1}^n a_i \cJ(U_{\Gamma^{\complement}})(\vect{u}^{(i)}, b_i) \right| -  \left| \int_{\Theta} a_{\vect{\omega}} \cJ(U_{\Gamma^{\complement}}) d\sigma db \right| }{C \|U\|_{s_{\ast}} }
\end{equation*}
Next, we bound the summation on $\Gamma^{\complement}$. For a set $E\subset \bbZ^{d-1}\times \bbZ$, let 
\begin{equation*}
    \cL_E(U) = \sum_{(\vect{\nu}, m)\in E} (1 + |\vect{\nu}|_1 + |m|)^{s_{\ast}} |\widehat{U}(\vect{\nu}, m)|. 
\end{equation*}

\begin{lemma}
    For any Fourier mode $\psi_{\vect{\nu}, m} = e^{{\rm i}(\vect{\nu}\cdot \vect{\theta} + m t)}$, 
    \begin{equation*}
        \left|  \sum_{i=1}^n a_i \cJ(\psi_{\vect{\nu}, m})(\vect{u}^{(i)}, b_i) \right| \lesssim_{d,k} n^{s_{\ast}}  (1 + |\vect{\nu}|_1 + |m|)^{s_{\ast}} \|g\|_{L^2(\Omega)}. 
    \end{equation*}
\end{lemma}

\begin{proof}
If $(\vect{\nu}, m)\in\Gamma$, we already have proved in Lemma~\ref{lem: invert} that there is a $\phi\in L^2(\Omega)$ that
\begin{equation*}
    \cT \phi = \cJ (\psi_{\vect{\nu}, m}),\qquad \phi\perp \Pi_k.
\end{equation*}
Then the summation gives
$$\left| \int_{\Omega} g \phi \right| \lesssim_{d,k}  \|g\|_{L^2(\Omega)}  \|\phi\|_{L^2(\Omega)} \lesssim_{d,k}   \|g\|_{L^2(\Omega)}  \| \psi_{\vect{\nu}, m}  \|_{s_{\ast}}. $$ 
For $(\vect{\nu}, m)\notin\Gamma$, we construct another function $W$ that matches $\psi_{\vect{\nu}, m}|$ on $Y$ since only those are the values used. 

Let $Y_t = \{t: (\vect{\theta}, t)\in Y\}$, each $(\vect{\theta}_i, t_i)$ at most has four contributions: $\pm t_i$, $\pm t_i + \pi$, where $t_i = \arccos(b_i)$. Consider $M = 8n$ Fourier modes in $t$ variable with frequencies $0, \Delta, \cdots, (M-1) \Delta$, where $\Delta = |m| + |\vect{\nu}|_1 + 2D + 3 - k$. By a similar argument of orthogonal projection as in~\eqref{eq: proj}, we can construct a trigonometric polynomial $H_{Y_t}$ in $t$ variable such that 
\begin{equation*}
    H_{Y_t} |_{Y_t} = 0, \qquad 0\le H_{Y_t}\le 1, \qquad \widehat{H_{Y_t}}(0) \ge 1 - \frac{{\rm card}(Y_t)}{M} \ge \frac{1}{2},
\end{equation*}
and its frequencies are all bounded by $\pm (M-1)\Delta$. Set 
\begin{equation*}
    W = \psi_{\vect{\nu}, m} \left(1 - \frac{H_{Y_t}(t)}{\widehat{H_{Y_t}}(0)} \right).
\end{equation*}
We observe that $W = \psi_{\vect{\nu}, m}$ on $Y$ and has frequencies $(\vect{\nu}, m + j\Delta)$, $0 < |j| < M$. These frequencies all belong to $\Gamma$ since 
\begin{equation*}
    |m + j\Delta| \ge \Delta - |m| = |\vect{\nu}|_1 + 2D + 3 - k.
\end{equation*}
Now we fall back on the previous case by replacing $ \psi_{\vect{\nu}, m} $ with $W$. The Parseval identity and the uniform bound of $W$ give 
\begin{equation*}
    \|W\|_{s_{\ast}} \lesssim_{d,k} (1 + M \Delta)^{s_{\ast}} \|W\|_{L^2({\mathbb T}^d)} \asymp_{d,k}  (1 + M \Delta)^{s_{\ast}} .
\end{equation*}
\end{proof}
Using the above lemma, we sum each Fourier mode multiplied by $|\widehat{U}(\vect{\nu}, m)|$, and it gives
\begin{equation*}
    \left|  \sum_{i=1}^n a_i \cJ(U_{\Gamma^{\complement}})(\vect{u}^{(i)}, b_i) \right| \lesssim_{d,k} n^{s_{\ast}} \cL_{\Gamma^{\complement}}(U).
\end{equation*}
Using the definition of $\cJ$ with symmetrized nodes, we have $\|\cJ(U_{\Gamma^{\complement}})\|_{\infty} \le \|U_{\Gamma^{\complement}}\|_{\infty} \le \sum_{(\vect{\nu},m)\in\Gamma^{\complement}} |\widehat{U}(\vect{\nu}, m)| \le \cL_{\Gamma^{\complement}}(U)$. Thus, 
\begin{equation*}
\left| \int_{\Theta} a_{\vect{\omega}} \cJ(U_{\Gamma^{\complement}}) d\sigma db \right| \lesssim_{d,k} \cL_{\Gamma^{\complement}}(U) \lesssim_{d,k}  n^{s_{\ast}}  \cL_{\Gamma^{\complement}}(U).
\end{equation*}
The two estimates lead to 
\begin{equation}\label{eq: lbd}
      \|f_{\vect{\omega}} - g\|_{L^2(\Omega)}  \ge \frac{ {\rm Re} \int_{\Theta} a_{\vect{\omega}} \cJ(U) d\sigma db - C_{d,k} n^{s_{\ast}} \cL_{\Gamma^{\complement}} (U)} {C \|U\|_{s_{\ast}} }
\end{equation}
We make the first integral explicit. 
Let $A_j = J^{-1/2} \omega_j^{-\beta}$, where $\beta=(d-1)(k+1/2)$. We replace $b=\cos(t)$ in~\eqref{eq: a} and $(1-b^2)^D = \sin^{2D}(t)$, $db=- \sin(t) dt$. Then 
\begin{equation*}
    a_{\vect{\omega}}(\cos t) \sin t dt = \mathsf{c} \sin^{2D+1} (t) \sum_{j=1}^J A_j \cos(\omega_j t) dt, \qquad 0 < t < \pi. 
\end{equation*}
On both hemispheres, let $\vect{u}'=(u_1,\dots, u_{d-1})$ be the projection coordinates that $u_i = \cos\theta_i$, using $|u_d| = \left(1 - \sum_{i=1}^{d-1}\cos^2 \theta_i \right)^{1/2}$ and $d\sigma = d\vect{u}' /(|u_d||\bbS^{d-1}|)$, then 
\begin{equation*}
    |u_d|^2 \sin^{2D+1}(t) d\sigma = \frac{1}{|\bbS^{d-1}|}\sin^{2D+1}(t) \left(1 - \sum_{i=1}^{d-1}\cos^2 \theta_i \right)^{1/2} \prod_{i=1}^{d-1} \left|\sin \theta_i\right| d\vect{\theta}, \qquad 0 < \theta_i < \pi.
\end{equation*}
This gives a combination of the prefactor in the first integral in~\eqref{eq: lbd} before the symmetrization of $U$ is applied  
\begin{equation*}
   \frac{2\mathsf{c}}{|\bbS^{d-1}|} \sin^{4D+2} (t) \left(1 - \sum_{i=1}^{d-1}\cos^2 \theta_i \right)^{1/2} \prod_{i=1}^{d-1} \left|\sin \theta_i \right| \sum_{j=1}^J A_j \cos(\omega_j t) d\vect{\theta}  dt 
\end{equation*}
The leading constant $2$ comes from two hemispheres. The prefactor does not change upon symmetrization in $(\vect{\theta}, t)$. Therefore, 
\begin{equation}\label{eq: int a}
    \int_{\Theta} a_{\vect{\omega}}\cJ(U) d\sigma db = \int_{ {\mathbb T}^{d-1}\times \mathbb T} U(\vect{\theta}, t) w(\vect{\theta}) \sin^{4D+2}(t)  \sum_{j=1}^J A_j \cos(\omega_j t)  d\vect{\theta} dt,  
\end{equation}
where 
\begin{equation}\label{eq: w}
    w(\vect{\theta}) = \frac{2 \mathsf{c}}{|\bbS^{d-1}|} \left(1 - \sum_{i=1}^{d-1}\cos^2 \theta_i \right)^{1/2} \prod_{i=1}^{d-1} \left|\sin \theta_i \right| .
\end{equation}

We need the following two lemmas to construct the test function $U$.
\begin{lemma}\label{lem: moment}
    Let $I_0=(-\frac{1}{2},\frac{1}{2})$ and $\eta_0\in C_c^\infty(I_0)$. On a bounded open interval $I$ centered at $y_I$, we set 
    \begin{equation*}
        \eta(y) = \eta_0\left(\frac{y-y_I}{|I|}\right),
    \end{equation*}
    whose support is a compact subset of $I$. For integers $N, p\ge 1$ and points $y_1,\dots, y_N\in I$, there exists $\kappa\in C_c^{\infty}(I)$ that interpolates $\kappa(y_i) = \eta(y_i)$ for $1\le i\le N$ and 
    \begin{equation*}
        \int_I (y-y_I)^{\alpha} \kappa(y) d y = 0, \quad (\alpha = 0, 1,\dots, p-1),\qquad \|\partial_y^r \kappa\|_{\infty} \lesssim_{p,r} \left(\frac{N}{|I|}\right)^r \quad (r\in\bbN).
    \end{equation*}
    Moreover, after periodization on a $2\pi$ period, $|\widehat{\kappa}(m)|\lesssim_p |I| \min\{1, (|m||I|)^p\}$ for $m\in\bbZ$. 
\end{lemma}

\begin{proof}
We normalize by $x = (y-y_I)/|I|$ and $x_i = (y_i - y_I)/|I|$. Fix a non-negative $\widetilde{\vartheta}\in C_c^{\infty}( (-1, 1) )$ and define 
\begin{equation*}
    \vartheta_0(x) = \frac{\widetilde{\vartheta}(x)}{\sum_{j\in \bbZ} \widetilde{\vartheta}(x - j)}.
\end{equation*}
This function is $1$-periodic. For $0 < \delta < 1$, let $\vartheta$ be the sum of $\vartheta_0\left( \frac{N x}{\delta} - j\right)$, $j\in\bbZ$ whose support contains some $x_i$, $i=1,\dots, N$. Each $x_i$ can stay in at most two such supports, each of size $\frac{2\delta}{N}$. Therefore,  
\begin{equation*}
    |\supp \vartheta| \le 2N \left( \frac{2\delta}{N} \right) = 4\delta,\qquad \vartheta(x_i) = 1,\quad i=1,\dots, N.
\end{equation*}
Moreover, 
\begin{equation*}
    \|\partial^r \vartheta\|_{\infty} \lesssim_r \left(\frac{N}{\delta}\right)^r. 
\end{equation*}
Now, we take a non-negative $\varphi\in C_c^{\infty}(I_0)$ which is strictly positive on an open subinterval and
\begin{equation*}
    \kappa_0(x) = \eta_0(x) \vartheta(x) + (1 - \vartheta(x)) \varphi(x) \sum_{l=0}^{p-1} c_{l} x^l.
\end{equation*}
The moment condition $\int_{I_0} x^{p}\kappa_0(x) dx = 0$ converts to a linear system:
\begin{equation*}
    \mathsf{G} \vect{c} = \vect{z},\qquad \mathsf{G}_{ij} = \int_{I_0} (1 - \vartheta) x^{i+j} \varphi dx,
\end{equation*}
where $\vect{c} = (c_0,\dots, c_{p-1})$, $\vect{z} = (z_0,\dots, z_{p-1})$ that 
\begin{equation*}
    z_l = -\int_{I_0} x^l \eta_0 \vartheta dx.
\end{equation*}
Each $z_l = \cO(\delta)$, the matrix $\mathsf{G}$ is nonsingular if $\delta$ is sufficiently small and we have uniformly bounded $\vect{c}$. Then $\|\partial^r \kappa_0\|_{\infty} \lesssim_{p,r} N^r$. Converting back using 
\begin{equation*}
    \kappa(y) = \kappa_0\left( \frac{ y - y_I}{|I|}\right),
\end{equation*}
we obtain $\kappa(y_i) = \eta(y_i)$ as well as the moment and derivative conditions. 

To estimate $\widehat{\kappa}(m)$, we subtract the first $p$ terms of the Taylor series of $e^{-{\rm i} m\pi (y-y_I)}$ since the moment condition cancels them. Using $\|\kappa\|_{\infty}$ is uniformly bounded, we obtain
\begin{equation*}
    |\widehat{\kappa}(m)| \lesssim_{p}  |I| \left({|m|}{|I|}\right)^p. 
\end{equation*}
We also have $ |\widehat{\kappa}(m)| \le \|\kappa\|_{L^1(I)} \lesssim_p |I|$.
\end{proof}

\begin{lemma}\label{lem: rot}
    Let $\vect{\zeta}$ be a random variable uniformly distributed on $[-\frac{1}{32(d-1)}, \frac{1}{32(d-1)}]^{d-1}$. Let $K\ge 1$ and $q > \frac{d-1}{2}$ be an integer. Suppose that $Z_{\vect{\zeta}}(\vect{\theta}, y)$ is a periodic function in $y$, smooth in both variables, and supported in a fixed compact subset of $(-\pi, \pi)^{d-1}$ for the $\vect{\theta}$ variable, and measurable in $\vect{\zeta}$. Then for every $K\ge1$,
\begin{equation}\label{eq: critical tilt}
    \Big\|\bbE_{\vect{\zeta}} Z_{\vect{\zeta}}
             (\vect{\theta},t+\vect{\zeta}\cdot\vect{\theta})\Big\|_{s_\ast}^2
    \lesssim_{d,k,q} K^h\sum_{|\vect{\alpha}|_1\le q}K^{-2|\vect{\alpha}|_1}
      \bbE_{\vect{\zeta}}\|\partial_{\vect{\theta}}^{\vect{\alpha}} Z_{\vect{\zeta}}
                    \|_{L^2(\mathbb T^{d-1};H^{k+1}(\mathbb T))}^2 .
\end{equation}
\end{lemma}

\begin{proof}
For $(\vect{\xi},m)\in\bbR^{d-1}\times\bbZ$, define its Fourier coefficient by
$$
  \widehat Z_{\vect{\zeta}}(\vect{\xi},m)
    =c_d \int_{{\mathbb T}^{d-1}}\int_{-\pi}^{\pi} Z_{\vect{\zeta}}(\vect{\theta},y)
       e^{-{\rm i}(\vect{\xi}\cdot\vect{\theta}+my)}
     dy d\vect{\theta},
$$
where $c_d$ is a normalization constant. 
Set $G_{\vect{\zeta}}(\vect{\theta},t)
=Z_{\vect{\zeta}}(\vect{\theta},t+\vect{\zeta}\cdot\vect{\theta})$. Substituting $y=t+\vect{\zeta}\cdot\vect{\theta}$
gives $\vect{\nu}\cdot\vect{\theta}+mt=(\vect{\nu}-m\vect{\zeta})\cdot\vect{\theta}+my$, hence
\[
  \widehat G_{\vect{\zeta}}(\vect{\nu},m)
    =\widehat Z_{\vect{\zeta}}(\vect{\nu}-m\vect{\zeta},m),
    \qquad (\vect{\nu},m)\in\bbZ^h\times\bbZ .
\]
Let $\vect{\xi}=\vect{\nu}-m\vect{\zeta}$ and $v(\vect{\xi})=(1+|\vect{\xi}|^2/K^2)^q$.
If the right-hand side of~\eqref{eq: critical tilt} is finite, by Fubini and Cauchy-Schwarz, 
\begin{equation}\label{eq: G}
 \big|\bbE_{\vect{\zeta}}\widehat{G}_{\vect{\zeta}}(\vect{\nu},m)\big|^2
 = \big|\bbE_{\vect{\zeta}}\widehat Z_{\vect{\zeta}}(\vect{\xi},m)\big|^2
  \le \bbE_{\vect{\zeta}}[v(\vect{\xi})^{-1}] 
  \bbE_{\vect{\zeta}}[v(\vect{\xi})|\widehat Z_{\vect{\zeta}}(\vect{\xi},m)|^2].
\end{equation}
For $m \ne 0$, the shifted variable $\vect{\xi}$ is uniformly distributed on a cube of side length $|m|/(16(d-1))$. Since $2q > d-1$,
\begin{equation*}
 \bbE_{\vect{\zeta}}[v(\vect{\xi})^{-1}]
 \le \left(\frac{16(d-1)K}{|m|}\right)^{d-1}
      \int_{\bbR^h}(1+|\vect u|^2)^{-q} d\vect u
 \lesssim_{d,q}(K/|m|)^{d-1} . 
\end{equation*}
For $m=0$, we have $v(\vect{\nu})^{-1} \le 1$. Thus 
\begin{equation*}
(1+m^2)^{s_\ast}\bbE_{\vect{\zeta}}[v(\vect{\xi})^{-1}]
\lesssim_{d,q}K^{d-1}(1+m^2)^{k+1}
\end{equation*}
for every $m$. For a fixed $\vect{\zeta}$, let $F=\partial_{\vect{\theta}}^{\vect{\alpha}}Z_{\vect{\zeta}}$, whose Fourier coefficient is
$\widehat F(\vect{\xi},m)=({\rm i}\vect{\xi})^{\vect{\alpha}}
 \widehat Z_{\vect{\zeta}}(\vect{\xi},m)$. Using Parseval's identity, we obtain
\[
 \begin{aligned}
  \sum_{\vect{\nu},m}(1+m^2)^{k+1}
      \big|({\rm i}\vect{\xi})^{\vect{\alpha}}\widehat Z_{\vect{\zeta}}(\vect{\xi},m)\big|^2
    &=\int_{\mathbb T^{d-1}}\|F(\vect{\theta},\cdot+\vect{\zeta}\cdot\vect{\theta})
                        \|_{H^{k+1}(\mathbb T)}^2\,d\vect{\theta}\\
    &=\|F\|_{L^2(\mathbb T^{d-1};H^{k+1}(\mathbb T))}^2 .
 \end{aligned}
\]
The last equality follows from $y$-periodicity. Expanding $v$ gives
$v(\vect{\xi})\lesssim_q\sum_{|\vect{\alpha}|_1\le q}
 K^{-2|\vect{\alpha}|_1}|\vect{\xi}^{\vect{\alpha}}|^2$.
Summing~\eqref{eq: G} with weight $(1+m^2)^{s_\ast}$ and using
the last identity gives~\eqref{eq: critical tilt}.
\end{proof}
We now can construct the test $U$.  Let $r_{\ast} = \lceil s_{\ast} \rceil$, $q_0 = 2 s_{\ast} > s_{\ast}$ and
    \begin{equation}\label{eq: eps}
        \eps = \min \left \{ \frac{1}{4d}, \frac{k+1}{4\beta + 16 r_{\ast}} \right \}. 
    \end{equation}
Assuming $n$ is sufficiently large. Let $\rho \ge 3$ be fixed. We consider $J$ frequencies arranged geometrically
\begin{equation*}
    n^{\eps} \le \omega_1 < \cdots < \omega_J \le n^{2\eps}, \qquad \omega_{j+1} \ge \rho \omega_j, \qquad \omega_j \equiv k+1 \pmod{2}
\end{equation*}
For $\rho$ sufficiently large (depends on $d, k$), we aim to find the test $U$ vanishing on $Y$ such that 
\begin{equation*}
     {\rm Re} \int_{\Theta} a_{\vect{\omega}} \cJ(U) d\sigma db  \gtrsim_{d, k} \sqrt{J}, 
\end{equation*}
and
\begin{equation*}
    \|U\|_{s_{\ast}} \lesssim_{d, k} \sqrt{J} \left(\frac{n}{J}\right)^{k+1},\qquad \cL_{\Gamma^{\complement}}(U) \lesssim_{d, k} n^{-q_0}. 
\end{equation*}
Recall the definition of $w$ as~\eqref{eq: w}, we can find a fixed non-negative function $\Psi\in C_c^{\infty}((-\pi, \pi)^{d-1})$ that 
\begin{equation}\label{eq: phi}
    \int_{ {\mathbb T}^{d-1} } \Phi w d\vect{\theta } > 0. 
\end{equation}

We first construct a common grid. Let $B = \frac{\lambda n}{J}$, $\lambda \ge 1$ and $p > r_{\ast}$ be an integer. Set 
\begin{equation*}
    K = \lceil n^{4\eps} \rceil ,\qquad m_0 =  \lceil n^{6\eps} \rceil,\qquad L = 2^{ \lceil 8\eps \log_2 n \rceil   }.
\end{equation*}
Thus $\omega_J/K$, $K/m_0$, $m_0/L$ are all at order of $n^{-2\eps}$. By the definition of $\omega_j$, we have 
\begin{equation*}
    \rho^{J-1} \le \frac{\omega_J}{\omega_1} \le n^{\eps},
\end{equation*}
hence $J\le 1 + \eps \log n/(\log \rho)$. 

For a fixed random variable $\vect{\zeta}$ in Lemma~\ref{lem: rot}, we divide each coordinate $\theta_i\in \mathbb T$ into $K$ equal intervals cyclically, $i=1,\dots, d-1$ and divide $y = t + \vect{\zeta}\cdot \vect\theta\pmod{2\pi}$ into $L$ equal intervals cyclically as well. Taking a partition of unity (e.g., $\vartheta_0$ from Lemma~\ref{lem: moment}) with support over three consecutive intervals for each coordinate, we have   
\begin{equation*}
    \sum_{v=0}^{L-1} \eta_v(y) = 1, \qquad \chi_{\vect{\iota}}(\vect{\theta}) =  \prod_{l=1}^{d-1} \chi_{\iota_l} (\theta_l),\qquad \sum_{\vect{\iota}\in \{0,\dots, K-1 \}^{d-1} }\chi_{\vect{\iota}}(\vect{\theta}) = 1.
\end{equation*}
Let $C(\vect{\iota}, v)$ be the support of the partition function $\eta_v\chi_{\vect{\iota}}$, and let $N_{\vect{\iota}, v}$ count the nodes of $Y$ that belongs to $C(\vect{\iota}, v)$, then  
\begin{equation}\label{eq: sum n}
    \sum_{\vect{\iota}, v} \mathbf{1}_{C(\vect{\iota}, v)} \le 3^d, \qquad   \sum_{\vect{\iota}, v} N_{\vect{\iota}, v}  =\sum_{(\vect{\theta}, t)\in Y} \sum_{\vect{\iota}, v} \mathbf{1}_{C(\vect{\iota}, v)}(\vect{\theta}, t + \vect{\zeta}\cdot \vect{\theta}) \le 3^d {\rm card}(Y) \lesssim_d n. 
\end{equation}
On each support $C(\vect{\iota}, v)$, if $N_{\vect{\iota}, v} = 0$, we set $\kappa_{\vect{\iota}, v} = 0$ on the support. Otherwise, we apply Lemma~\ref{lem: moment} such that for all $(\vect{\theta}^{(i)}, t_i)\in Y\cap C(\vect{\iota}, v)$, 
\begin{equation*}
\kappa_{\vect{\iota}, v}(y_i) = \eta_{v}(y_i),\qquad y_i = t_i + \vect{\zeta}\cdot \vect{\theta}^{(i)}. 
\end{equation*}
The derivatives are bounded by 
\begin{equation*}
    \|\partial_{\vect{\theta}}^{\vect{\alpha}}   \partial_y^r (\chi_{\vect{\iota}} \kappa_{\vect{\iota}, v}  )\|_{\infty} \lesssim_{p, \vect{\alpha}, r} K^{|\vect{\alpha}|_1} (L N_{\vect{\iota}, v})^r. 
\end{equation*} 
Moreover, using $2\beta = (d-1)(2k+1)$, on an subinterval $I_v$ of $y$ variable, 
\begin{equation*}
    \|\omega_j^{\beta}\partial_y^{k+1} \kappa_{\vect{\iota}, v} \|_{L^2(I_v)}^2\lesssim_{d,k,p} L^{-1} \omega_j^{2\beta} (L N_{\vect{\iota}, v})^{2k+1} = N_{\vect{\iota}, v} (L N_{\vect{\iota}, v} \omega_j^{d-1})^{2k+1} .
\end{equation*}
We consider two regimes based on the local estimate above.  
\begin{enumerate}
    \item Regime I: $L N_{\vect{\iota}, v} \omega_j^{d-1} \le B$. 
    \item Regime II: $L N_{\vect{\iota}, v} \omega_j^{d-1} > B$.
\end{enumerate}
Thus, for a fixed index $(\vect{\iota}, v)$, the frequencies $\omega_j$ can be split into two ranges, and we have 
\begin{equation}\label{eq: sum wj}
    \sum_{j\in {\rm Regime\, I}} \omega_j^{\beta} \le \frac{1}{1 - \rho^{-\beta}} \left( \frac{B}{L  N_{\vect{\iota}, v} } \right)^{k+1/2},\qquad \sum_{j\in {\rm Regime\, II}} \frac{1}{L \omega_j^{d-1}} \le \frac{1}{1- \rho^{-(d-1)}} \frac{ N_{\vect{\iota}, v}}{B }  .
\end{equation}
For each $1\le j\le J$, let $Q_j$ be the smallest power of two that 
\begin{equation*}
    4 \omega_j \le Q_j < 8\omega_j < L, \qquad Q_j \mid L. 
\end{equation*}
Thus $Q_j\asymp \omega_j$. We divide the subintervals $I_v$, $0\le v\le L-1$ into $L/Q_j$ groups evenly, each subinterval $I_v$ is assigned to group $r(v)$ that 
\begin{equation*}
    r(v) \equiv v \pmod{L/Q_j}. 
\end{equation*}
Each group consists of $Q_j$ subintervals with spacing of size $\frac{2\pi}{Q_j}$, we set 
\begin{equation*}
    W_{j, r} = \sum_{v: r(v) = r} \eta_v. 
\end{equation*}
Since $\eta_v$ forms a partition of unity and has a mean value of $\frac{1}{L}$, 
\begin{equation*}
    \sum_{r} W_{j, r} = 1,\qquad \supp \widehat{W}_{j, r} \subset Q_j \bbZ,\qquad \widehat{W}_{j, r}(0) = \frac{Q_j}{L}.
\end{equation*}
Within each group $(j,r)$, we set $Y_{j,r}\subset {\mathbb T}^{d-1}\times {\mathbb T}$ as the set of geometric centers of $C(\vect{\iota}, v)$ if it is in Regime II. Let $\Lambda_j = \{0, \cdots, \lfloor \omega_j/(32dp)  \rfloor \}^d$, by a similar construction as~\eqref{eq: proj}, we can find a trignometric polynomial $H_{Y_{j,r}}$ whose Fourier support belongs to the Minkowski difference $\Lambda_j - \Lambda_j$ such that
\begin{equation*}
    0\le H_{Y_{j,r}} \le 1, \qquad H_{Y_{j,r}} |_{Y_{j,r}} = 0, \qquad \int_{{\mathbb T}^{d-1} \times \mathbb T } (1 - H_{Y_{j,r}}) \le \frac{{\rm card}(Y_{j,r})}{{\rm card}(\Lambda_j)}.
\end{equation*}
We set the damping trignometric polynomial $P_{j,r} = H_{Y_{j,r}}^p$. If $Y_{j,r}=\varnothing$, $P_{j,r} = 1$.

\begin{lemma}\label{lem: reg 2}
Fix $j$. In each group $r$, the polynomial $P_{j,r}$ satisfies 
\begin{equation*}
    0\le P_{j, r}\le 1,\qquad \int_{\mathbb{T}^{d-1}\times \mathbb T} (1 - P_{j, r})\lesssim_{p,d} \omega_j^{-d} {\rm card}(Y_{j,r}). 
\end{equation*}
Its Fourier support $(\vect{\nu}, \ell)$ satisfies $$|\vect{\nu}|_1, |\ell| \le \frac{\omega_j}{32}.$$ On every $C(\vect{\iota}, v)$ of Regime II in this group, 
\begin{equation*}
    |\partial^{\vect{\alpha}} P_{j, r}| \lesssim_p \omega_j^{|\vect{\alpha}|_1} (\omega_j/K)^{p - |\vect{\alpha}|_1},\qquad |\vect{\alpha}|_1 < p. 
\end{equation*}

\end{lemma}

\begin{proof}
    The upper and lower bounds of $P_{j,r}$ come from the bounds of $H_{Y_{j,r}}$. Moreover, using $1 - x^p\le p (1-x)$ for $x\in [0, 1]$, we have 
    \begin{equation*}
     \int_{\mathbb{T}^{d-1}\times \mathbb T} (1 - P_{j, r})\le p \frac{{\rm card}(Y_{j,r})}{{\rm card}(\Lambda_j)} \asymp_{p,d} \omega_j^{-d} {\rm card}(Y_{j,r}).
    \end{equation*}
    The Fourier support of $P_{j,r}$ can at most enlarge $p$ times of $H_{Y_{j,r}}$, thus $|\vect{\nu}|_1\le (d-1) p (\frac{\omega_j}{32 dp}) < \frac{\omega_j}{32}$, the same bound  applies to $|\ell|$.

    Let $\vect{x}_c$ be the geometric center of the supprt $C(\vect{\iota}, v)$. We have $H_{Y_{j,r}}( \vect{x}_c  ) = 0$, thus 
    \begin{equation*}
        \partial^{\vect{\alpha}} H_{Y_{j,r}}^p(\vect{x}_c) = 0,\qquad |\vect{\alpha}| < p. 
    \end{equation*}
    Then using a Taylor expansion around $\vect{x}_c$ gives
    \begin{equation*}
        \sup_{ C(\vect{\iota}, v) } |\partial^{\vect{\alpha}} P_{j, r}| \lesssim_p ({\rm diam}( C(\vect{\iota}, v))  )^{p - |\vect{\alpha}|_1}  \max_{|\vect{\alpha}|_1 = p} \|\partial^{\vect{\alpha}} P_{j, r}\|_{\infty} \lesssim_p K^{-(p-|\vect{\alpha}|_1)} \omega_j^p.
    \end{equation*}
\end{proof}
With $y = t + \vect{\zeta}\cdot \vect{\theta}$, we define 
\begin{equation}\label{eq: def u}
\begin{aligned}
    M_j(\vect{\theta}, t) &= \Phi(\vect{\theta}) e^{{\rm i}\omega_j t} \sum_{r} W_{j, r}(y) P_{j, r}(\vect{\theta}, y), \\
    R_j(\vect{\theta}, t) &= \Phi(\vect{\theta}) e^{{\rm i}\omega_j t} \sum_{(\vect{\iota}, v)} \chi_{\vect{\iota}}(\vect{\theta}) \kappa_{\vect{\iota}, v}(y)  P_{j, r(v)}(\vect{\theta}, y), \\
    U(\vect{\theta}, t) &= \bbE_{\vect{\zeta}} \sum_{j=1}^J \omega_j^{\beta} (M_j - R_j),
\end{aligned}
\end{equation}
where $\Phi$ is fixed in~\eqref{eq: phi}. Using $\sum_{\vect{\iota}} \chi_{\vect{\iota}} = 1$, 
\begin{equation*}
    M_j - R_j = \Phi e^{{\rm i}\omega_j t} \sum_{(\vect{\iota}, v)} \chi_{\vect{\iota}}(\vect{\theta}) (\eta_v(y) - \kappa_{\vect{\iota}, v}(y)) P_{j, r(v) }(\vect{\theta}, y).
\end{equation*}
The choice of $ \kappa_{\vect{\iota}, v}$ makes the above vanish on $Y$. Thus $U = 0$ on $Y$.

\begin{lemma}\label{lem: u}
Let $p = p(d, k)$ be sufficiently large, then 
\begin{equation*}
    \|U\|_{s_{\ast}} \lesssim_{d, k, p} \sqrt{J} B^{k+1},\qquad B = \lambda n/J. 
\end{equation*}
\end{lemma}
\begin{proof}
Split the sum $R_j = R_j^{\rm I} + R_j^{\rm II}$ into Regimes I and II. Let $q = \lfloor (d-1)/2 \rfloor + 1 > \frac{d-1}{2}$. Define
\begin{equation*}
\begin{aligned}
  Z_{\vect{\zeta}}(\vect{\theta}, y) &= \sum_{j} \omega_j^{\beta} R_j^{\rm I}(\vect{\theta}, y - \vect{\zeta}\cdot \vect{\theta}) = \sum_{(\vect{\iota}, v)} Z_{\zeta, \vect{\iota}, v}(\vect{\theta}, y), \\ 
 Z_{\zeta, \vect{\iota}, v}(\vect{\theta}, y) &= \Phi(\vect{\theta}) \chi_{\iota}(\vect{\theta}) \kappa_{\vect{\iota}, v}(y) \sum_{j\in {\rm Regime\, I}} \omega_j^{\beta} e^{{\rm i} \omega_j (y - \vect{\zeta}\cdot \vect{\theta})} P_{j, r(v)}. 
\end{aligned}
\end{equation*}
By product rule, $\|\partial^{\vect{\alpha}} P_{j, r(v)}\|_{\infty} \lesssim_{p, \vect{\alpha}} \omega_j^{|\vect{\alpha}|_1}$, and $\omega_j \le \min \{ K, L N_{\vect{\iota} , v}\}$. Thus, for $|\vect{\alpha}|_1\le q$ and $0\le s \le k+1$, we obtain
\begin{equation*}
    |\partial_{\vect{\theta}}^{\vect{\alpha}}  \partial_y^s Z_{\vect{\zeta}, \vect{\iota}, v}| \lesssim_{d,k,p} \mathbf{1}_{C(\vect{\iota}, v)} K^{|\vect{\alpha}|_1 } (L N_{\vect{\iota}, v})^s \sum_{j\in {\rm Regime\, I}} \omega_j^{\beta}.
\end{equation*}
Thus, using ${\rm Vol}(C(\vect{\iota}, v)) \lesssim_d K^{-(d-1)} L^{-1}$, ~\eqref{eq: sum wj}, and each point stays in at most $3^d$ sets of $C(\vect{\iota}, v)$,   
\begin{equation*}
\begin{aligned}
    K^{-2|\vect{\alpha}|_1} \|\partial_{\vect{\theta}}^{\vect{\alpha}} Z_{\vect{\zeta}}\|^2_{L^2(\mathbb T^{d-1}; H^{k+1}(\mathbb T))} &\lesssim_{d,k,p} K^{-(d-1)} L^{2k+1}\sum_{(\vect{\iota}, v)} N_{\vect{\iota}, v}^{2(k+1)} \left( \sum_{j\in {\rm Regime\, I}} \omega_j^{\beta} \right)^2 \\
    &\lesssim_{d,k,p} K^{-(d-1)} B^{2k+1} \sum_{(\vect{\iota}, v)} N_{\vect{\iota}, v}. 
\end{aligned}
\end{equation*}
By Lemma~\ref{lem: rot} and~\eqref{eq: sum n},
\begin{equation*}
    \left\| \bbE_{\vect{\zeta}} \sum_{j} \omega_j^{\beta} R_j^{\rm I} \right\|_{s_{\ast}}^2 \lesssim_{d,k,p} B^{2k+1} \bbE_{\vect{\zeta}} \sum_{(\vect{\iota}, v)} N_{\vect{\iota}, v} \lesssim_{d,k,p} n B^{2k+1} = J B^{2(k+1)}/\lambda. 
\end{equation*}
Next, we estimate $\|M_j\|_{s_{\ast}}$. For a fixed $\vect{\zeta}$, using Parseval's identity,  
\begin{equation*}
   \|M_j\|_{s_{\ast}} \lesssim_{d,k}\sum_{s = 0}^{r_{\ast}} \|\partial_t^{s} M_j\|_{L^2}.
\end{equation*}
Since $\|\partial_y^s \eta_v\|_{\infty} \lesssim_{d,k} L^s$, and the support of $\eta_v$ can overlap with at most two neighbors, 
\begin{equation*}
    \|\partial_t^s M_j\|_{\infty} \lesssim_{d,k} L^s.
\end{equation*}
Thus, by~\eqref{eq: eps},
\begin{equation}\label{eq: m}
    \sum_{j} \omega_j^{\beta} \|M_j\|_{s_{\ast}} \lesssim_{d,k} J ( n^{2\eps\beta} ) L^{r_{\ast}} \lesssim_{d,k} J n^{\eps (2\beta + 8 r_{\ast})} \le J n^{(k+1)/2} = o(\sqrt{J} B^{k+1}).  
\end{equation}
Similarly, using Lemma~\ref{lem: reg 2}, we have the estimate for $0\le s\le r_{\ast}$, 
\begin{equation*}
    \|\partial_t^s R_j^{\rm II}\|_{\infty} \lesssim_{d,k,p} (L n)^{s} (\omega_j/K)^{p-r_{\ast}}, 
\end{equation*}
Using $J = \cO(\log n)$ and taking $p=p(d,k)$ sufficiently large (independent of $n$), 
\begin{equation}\label{eq: 2}
    \sum_{j} \omega_j^{\beta} \|R_j^{\rm II}\|_{s_{\ast}} \lesssim_{d,k,p} J n^{2\eps \beta + r_{\ast} + 8\eps r_{\ast} - 2\eps (p-r_{\ast})} \lesssim_{d,k,p} n^{-p_0}.
\end{equation}
Combining~\eqref{eq: m},~\eqref{eq: 2} and triangle inequality after the expectation over $\vect{\zeta}$, we obtain the desired estimate of $\|U\|_{s_{\ast}}$. 
\end{proof}

In the first integral of~\eqref{eq: int a}, we find that the Fourier modes of $U$ in the $t$ variable can contribute only when
$|m|\le 4D+2+\omega_J \le m_0 \asymp n^{6\eps}$. 

\begin{lemma}\label{lem: res}
    Let $p=p(d,k)$ be sufficiently large. For each $\vect{\zeta}$ in Lemma~\ref{lem: rot}, we have 
    \begin{equation}\label{eq: res}
        \sum_{j=1}^J \omega_j^{\beta} \left[  \cL_{\Gamma^{\complement}}(M_j - R_j) + \cL_{ \{ |m| \le |m_0| \}  } (R_j) \right]\lesssim_{d,k,p} n^{-q_0},
    \end{equation}
    where $m_0 > \omega_J + 4D + 2$. Moreover, every frequency $m$ of $M_j$ in the $t$ variable satisfies $|m|\ge 31 \omega_j / 32$.
\end{lemma}
\begin{proof}
For a fixed support $C(\vect{\iota}, v)$ and a Fourier mode $(\vect{\nu}_0. \ell)$ of $P_{j, r(v)}$, the change of variable $y = t + \vect{\zeta}\cdot \vect{\theta}$ gives
\begin{equation*}
\begin{aligned}    
&(\vect{\nu}_0 - \vect{\nu})\cdot \vect{\theta} + \ell y + (\omega_j - m) t = - (\vect{\nu} - \vect{a})\cdot \vect{\theta} - \mu y, 
\end{aligned}
\end{equation*}
where $\vect{a} = \vect{\nu}_0 + (m - \omega_j) \vect{\zeta}$ and $\mu = m - \omega_j - \ell$. Then
\begin{equation*}
\begin{aligned}
    \widehat{R}_j(\vect{\nu}, m) &= \sum_{\vect{\iota}, v} \sum_{\vect{\nu}_0, \ell} \widehat{P}_{j, r(v)}(\vect{\nu_0}, \ell) \widehat{\kappa}_{\vect{\iota}, v}(\mu) \widehat{\Phi \chi_{\vect{\iota}}}(\vect{\nu} - \vect{a}), \\
    \widehat{M}_j(\vect{\nu}, m) &= \sum_{r} \sum_{\vect{\nu}_0, \ell} \widehat{P}_{j, r}(\vect{\nu_0}, \ell) \widehat{W}_{j,r}(\mu) \widehat{\Phi}(\vect{\nu} - \vect{a}). 
\end{aligned}
\end{equation*}
Notice that $\widehat{W}_{j,r}$ is supported on $Q_j\bbZ$ with $Q_j \ge 4 \omega_j$, thus $\widehat{M}_j$ has support for $m \in \omega_j + \ell + Q_j \bbZ$, with $|\ell|\le \frac{\omega_j}{32}$ in Lemma~\ref{lem: reg 2}. Thus $|m|\ge \frac{31}{32}\omega_j$. In addition, since $\Phi, \chi_{\vect{\iota}}\in C_c^{\infty}(\mathbb T^{d-1})$, we have 
\begin{equation*}
    |\widehat{\Phi\chi_{\iota}}(\vect{\xi})|\lesssim_{d,k,s} (1 + |\vect{\xi}|_1/K)^{-s},\qquad |\widehat{\Phi}(\vect{\xi})| \lesssim_{d,k,s} (1 + |\vect{\xi}|_1)^{-s}. 
\end{equation*}

On $|m| < m_0$, we have $|\mu| \le 2 m_0$ and $|\vect{a}|_1 \lesssim_d m_0$, by Lemma~\ref{lem: moment}, 
\begin{equation*}
    |\widehat{\kappa}(\mu)| \lesssim_{p} L^{-1} (m_0/L)^{p}. 
\end{equation*}
Set $s_0 = r_{\ast} + d $. Using 
\begin{equation*}
    1 + |\vect{\nu}|_1 + |m| \lesssim_d (1 + m_0 + K) (1 + |\vect{\nu} - \vect{a}|_1 / K),
\end{equation*}
we obtain for each $|m|\le m_0$, 
\begin{equation}\label{eq: mid}
\begin{aligned}
    \sum_{\vect{\nu}\in\bbZ^{d-1}} (1 + |\vect{\nu}|_1 + |m|)^{s_{\ast}} |\widehat{\Phi\chi_{\vect{\iota}}}(\vect{\nu} - \vect{a})| &\lesssim_{d, k} (1 + m_0 + K)^{s_{\ast}} \int_{\bbR^{d-1}} (1 + |\vect{z}|_1/K)^{s_{\ast} - s_0} d\vect{z}\\& \asymp_{d,k} (1 + m_0 + K)^{s_{\ast}} K^{d-1}.
\end{aligned}
\end{equation}
The integrability is guaranteed by $s_0 - s_{\ast} \ge d > d-1$. 

By the triangle inequality, 
\begin{equation*}
    \cL_{\Gamma^{\complement}}(M_j - R_j) \le  \cL_{\Gamma^{\complement}}(M_j) +  \cL_{\Gamma^{\complement}\cap \{|m| \le m_0\} }(R_j) +  \cL_{\Gamma^{\complement}\cap \{|m| > m_0\} }(R_j). 
\end{equation*}
The second term corresponds to~\eqref{eq: mid} before summing over $m$. For the first term, $\widehat{M_j}(\vect{\nu}, m)$ is supported on $|m|\ge \frac{31}{32}\omega_j$. For the third term,  $|m| > m_0 > \omega_j$. In these two cases, $\omega_j < \frac{32}{31}|m|$, thus using $|\vect{\zeta}|_1 \le \frac{1}{32}$ and Lemma~\ref{lem: reg 2}, 
\begin{equation*}
    |\vect{a}|_1 \le \frac{\omega_j}{32} + (|m| + \omega_j)/32 < \frac{|m|}{10},\qquad |\vect{\nu}|_1 > |m| - (2D+3-k) > \frac{|m|}{2} 
\end{equation*}
for sufficiently large $n$. It implies that $|\vect{\nu} - \vect{a}|_1 \gtrsim |\vect{\nu}|_1 + |m|$ and 
\begin{equation*}
    \begin{aligned}
        |\widehat{\Phi\chi_{\iota}}(\vect{\xi})| &\lesssim_{d,k,p} K^{p + s_0} (1 + |\vect{\nu}|_1 + |m|)^{-p-s_0},\\
        |\widehat{\Phi}(\vect{\nu} - \vect{a})|&\lesssim_{d,k,p} (1 + |\vect{\nu}|_1 + |m|)^{-p-s_0}.
    \end{aligned}
\end{equation*}
Therefore, for $T\ge 1$, we have
\begin{equation*}
    \sum_{|\vect{\nu}|_1 + |m| > T} (1 + |\vect{\nu}|_1 + |m|)^{s_{\ast} - p - s_0} \lesssim_d T^{-p}.
\end{equation*}
Take $T = m_0$ for $R_j$. We obtain 
\begin{equation*}
    \sum_{(\vect{\nu}, m)\in \Gamma^{\complement}\cap \{|m| > m_0\} }  (1 + |\vect{\nu}|_1 + |m|)^{s_{\ast}} |\widehat{\Phi\chi_{\vect{\iota}}}(\vect{\nu} - \vect{a})| \lesssim_{d,k,p} K^{s_0} (K/m_0)^p. 
\end{equation*}
Similarly, take $T=\frac{31}{32}\omega_j$ for $M_j$. We get 
\begin{equation*}
 \sum_{(\vect{\nu}, m)\in \Gamma^{\complement}}  (1 + |\vect{\nu}|_1 + |m|)^{s_{\ast}} | \widehat{\Phi}(\vect{\nu} - \vect{a})| \lesssim_{d,k,p} \omega_j^{-p}.
\end{equation*}
Notice that $|\widehat{\kappa}_{\vect{\iota}, v}|\lesssim_p L^{-1}$ and $|\widehat{W}_{j, r}| \le Q_j/L\asymp \omega_j/L$ for each group, and $P_{j, r}$ has at most $\cO(\omega_j^d)$ Fourier modes which are bounded by absolute constants. We can bound the left-hand side of~\eqref{eq: res} by 
\begin{equation*}
\begin{aligned}
&\lesssim_{d,k,p}   J \omega_J^{\beta+d} \omega_1^{-p}  \\ &\qquad + J \omega_J^{\beta+d} K^{d-1} L \left[  m_0 L^{-1} (m_0/L)^{p} (1 + m_0 + K)^{s_{\ast}} K^{d-1} + L^{-1} K^{s_0} (K/m_0)^p  \right] \\
& \lesssim_{d,k,p} n^{C_{d,k} - p\eps } + n^{C_{d,k} - 2p\eps},
\end{aligned}
\end{equation*}
where we have used $K/m_0\lesssim n^{-2\eps}$ and $m_0/L\lesssim n^{-2\eps}$. Therefore, for sufficiently large $p$ that $\eps p \ge C_{d,k} + q_0$ proves~\eqref{eq: res}.
\end{proof}

\begin{lemma}\label{lem: int bd}
    Fix $p=p(d,k)$ sufficiently large as in Lemma~\ref{lem: u} and Lemma~\ref{lem: res}. For $\lambda$, $\rho$ sufficiently large in terms of $d, k$, we have 
    \begin{equation*}
        {\rm Re} \int_{\Theta} a_{\vect{\omega}} \cJ(U) d\sigma db \gtrsim_{d,k} \sqrt{J}
    \end{equation*}
    for sufficiently large $n$.
\end{lemma}
\begin{proof}
    Using~\eqref{eq: int a} and the definition of $U$ in~\eqref{eq: def u}, 
    \begin{equation*}
        \int_{\Theta} a_{\vect{\omega}} \cJ(U) d\sigma db = \bbE_{\vect{\zeta}} \sum_{i,j=1}^J A_i \omega_j^{\beta} \aver{M_j - R_j, w(\vect{\theta}) T_i(t)},\qquad T_i(t) = \sin^{4D+2} (t) \cos(\omega_i t),
    \end{equation*}
    where $A_i = J^{-1/2} \omega_i^{-\beta}$ and
    the factor $T_i$ has frequencies bounded by $4D+2 + \omega_i < m_0$ for sufficiently large $n$. Fix $\vect{\zeta}$,  
    \begin{equation*}
    \begin{aligned}
        |\aver{R_j, w(\vect{\theta}) T_i(t) }| &= \left|   \sum_{\vect{\nu}\in\bbZ^{d-1}} \sum_{|m| < m_0}  \widehat{R}_j(\vect{\nu}, m) \overline{\widehat{w}(\vect{\nu})} \overline{\widehat{T}_i(m)}\right|\\
        &\le \|w\|_{\infty} \cL_{ \{|m| \le m_0\} }(R_j).
    \end{aligned}
    \end{equation*}
    Thus,
    \begin{equation*}
        \sum_{i,j=1}^J A_i \omega_j^{\beta}  |\aver{R_j, w(\vect{\theta}) T_i(t) }| \le \|w\|_{\infty} \left(  \sum_{i=1}^J A_i\right) \sum_{j=1}^J \omega_j^{\beta} \cL_{ \{|m| \le m_0\} }(R_j).
    \end{equation*}
    Using Lemma~\ref{lem: res}, and $\sum_{i=1}^J A_i \le J^{-1/2}\omega_1^{-\beta}/(1 - \rho^{-\beta})\lesssim 1$, the above summation $\lesssim_{d,k,p} n^{-q_0}$. 

    For the contribution from $M_j$. We first consider the diagonal part $i=j$. Taking $n$ sufficiently large that $2 \omega_j > 4D + 2$ for all $j=1,\dots, J$, the orthogonality and~\eqref{eq: phi} lead to
    \begin{equation*}
        \aver{\Phi e^{{\rm i} \omega_j t}, w T_j} = \frac{1}{2} \int_{\mathbb T^{d-1}} \Phi w d\vect{\theta} \int_{\mathbb T} \sin^{4D+2} (t) dt := c_0 > 0.
    \end{equation*}
    Since $\sum_{r} W_{j, r} = 1$ for every $j=1,\dots, J$ and $0\le P_{j, r}\le 1$, we have
    \begin{equation*}
    \begin{aligned}
        \left| \aver{M_j, w T_j} - c_0 \right| &\lesssim_{d, k} \sum_{r} \int_{\mathbb T^{d-1}\times \mathbb T} W_{j, r}(y) (1 - P_{j, r}(\vect{\theta}, y) ) d\vect{\theta} d y  \\
        &= \frac{Q_j}{L} \sum_{r} \int_{\mathbb T^{d-1}\times \mathbb T} (1 - P_{j, r}) d\vect{\theta} dy \\
        &\lesssim_{d,k,p} \sum_{(\vect{\iota}, v)\in {\rm Regime\, II}\,\text{at }j} \frac{1}{L\omega_j^{d-1}} .
    \end{aligned}
    \end{equation*}
    The second identity is because of the Fourier support in $y$ of $W_{j,r}$ is $Q_j\bbZ$ while the Fourier support of $P_{j,r}$ in $y$ is $[-\frac{\omega_j}{32}, \frac{\omega_j}{32}]$, the only overlap is zero frequency. Therefore, using $A_j\omega_j^{\beta} = J^{-1/2}$, and $\frac{1}{L\omega_j^{d-1}} < \frac{N_{\vect{\iota}, v}}{B}$ for Regime II, 
    \begin{equation}\label{eq: diag}
    \begin{aligned}
        \sum_{j=1}^J A_j\omega_j^{\beta} \left| \aver{M_j, w T_j} - c_0 \right| &\lesssim_{d,k,p} \sum_{j=1}^J  \sum_{(\vect{\iota}, v)\in {\rm Regime\, II}\,\text{at }j} \frac{1}{\sqrt{J} L\omega_j^{d-1}} \\& \lesssim_{d,k,p} \frac{\sum_{\vect{\iota}, v} N_{\vect{\iota}, v}}{B\sqrt{J}} \lesssim_{d,k,p} \frac{\sqrt{J}}{\lambda}.
    \end{aligned}
    \end{equation}
For $i > j$, we have the frequency in $T_i$ bounded by $\omega_j/\rho + 4D + 2 < \frac{31}{32}\omega_j$ for large $n$. Thus, 
\begin{equation*}
    \aver{M_j, w T_i} = 0.
\end{equation*}
For $i < j$, we use $\|M_j\|_{\infty} \le \|\Phi\|_{\infty}$, and $A_i \le A_j \rho^{-(i-j)\beta}$. Then
\begin{equation}\label{eq: off}
    \sum_{j=1}^J \sum_{i > j} A_i |\aver{M_j, w T_i}|\lesssim_{d,k} \frac{\sum_{j=1}^J \omega_j^{\beta} A_j }{\rho^{\beta} - 1} = \frac{\sqrt{J}}{\rho^{\beta} - 1}.
\end{equation}
Choose $\rho$ and $\lambda$ sufficiently large such that~\eqref{eq: diag} and~\eqref{eq: off} contribute at most $\frac{c_0}{4}\sqrt{J}$, and we obtain the desired bound after taking the expectation over $\vect{\zeta}$.
\end{proof}

Now, fix $\rho$ and $\lambda$ sufficiently large. Apply Lemma~\ref{lem: int bd}, Lemma~\ref{lem: res}, and Lemma~\ref{lem: u}, and use $s_{\ast} < q_0 = 2 s_{\ast}$, $J \asymp \log (n+2)$,   
\begin{equation*}
    \|f_{\vect{\omega}} - g\|_{L^2(\Omega)} \ge \frac{c_{d,k}\sqrt{J} - C_{d,k} n^{s_{\ast} - q_0}}{C'_{d,k} \sqrt{J} (\lambda n/J)^{k+1} } \gtrsim_{d,k} \left(\frac{\log(n+2)}{n}\right)^{k+1},
\end{equation*}
which gives the lower bound of $E_n(s)$ at $s = s_{\rm c}$.

\section{Conclusion}\label{sec: con}
This work studies the sharp $L^2$ approximation rate for $H^s(\mathbb{B}_1^d)$ functions by a shallow $\relu^k$ neural network when $d\ge 2$. For the upper bound, we decompose the Fourier space into dyadic bands and construct shallow $\relu^k$ networks for each band. For the lower bound, we use the standard polynomial approximation for $s > s_{\rm c}$, and modify a single Fourier mode as a test function for $s < s_{\rm c}$. The critical case $s=s_{\rm c}$ requires special care to recover the sharpness for the additional $\log^{k+1}(n+2)$ factor. Instead of modifying one single Fourier mode, we need to adopt $\cO(\log n)$ Fourier modes across geometrically separated scales.

\section*{Acknowledgement}
YZ was partially funded by NSF grant DMS-2309530.

\bibliographystyle{siam}
\bibliography{main}

@article{mao2026approximation,
  title={Approximation rates for shallow {$\mathrm{ReLU}^k$} neural networks on {Sobolev} spaces via the {Radon} transform},
  author={Mao, Tong and Siegel, Jonathan W. and Xu, Jinchao},
  journal={SIAM Journal on Mathematical Analysis},
  volume={58},
  number={2},
  pages={1171--1186},
  year={2026},
  publisher={SIAM}
}

@article{li2026shallow,
  title={Shallow neural network approximation in mixed {Sobolev} spaces},
  author={Li, Yuwen and Zhang, Guozhi},
  journal={arXiv preprint arXiv:2609.05263},
  year={2026}
}

@article{helgason1965radon,
  title={The {Radon} transform on {Euclidean} spaces, compact two-point homogeneous spaces and {Grassmann} manifolds},
  author={Helgason, Sigurdur},
  journal={Acta Mathematica},
  volume={113},
  pages={153--180},
  year={1965},
  publisher={Institut Mittag-Leffler}
}

@article{ludwig1966radon,
  title={The {Radon} transform on {Euclidean} space},
  author={Ludwig, Donald},
  journal={Communications on Pure and Applied Mathematics},
  volume={19},
  number={1},
  pages={49--81},
  year={1966},
  publisher={Wiley}
}

@article{ramm1995radon,
  title={The {Radon} transform is an isomorphism between {$L^2(B_a)$} and {$H_e(Z_a)$}},
  author={Ramm, A. G.},
  journal={Applied Mathematics Letters},
  volume={8},
  number={1},
  pages={25--29},
  year={1995},
  publisher={Elsevier}
}
\end{document}